%% file: main.tex
\documentclass[11pt]{amsart}

\input{preamble}

\title[Random Rotar CLT via Trotter Operators]{Non-asymptotic bounds for the random Rotar central limit theorem via Trotter operators}
\author[T.~M.~Tuong]{Tran Manh Tuong}
\address{Faculty of Data Science, University of Finance -- Marketing, Ho Chi Minh City, Vietnam}
\email{tmtuong@ufm.edu.vn}
\thanks{In memory of Associate Professor Tran Loc Hung, whose preprints~\cite{hung2023classical,hung2023rotar} this work continues.}
\date{\today}

\begin{document}

\begin{abstract}
We give a Trotter-operator proof of the sufficiency part of the non-classical Rotar central limit theorem for sums of a random number of independent, not necessarily identically distributed random variables, together with explicit non-asymptotic bounds. The proof avoids characteristic functions, asymptotic infinitesimality, and any uniform bound on the variance sums: integration by parts on the Taylor remainder yields a single-summand representation that self-normalizes through the global bound $\int_{\RR} |u|\,|F_j(u) - \Phi_j(u)|\,du \le \sigma_j^2$. In terms of a parameter-free Rotar characteristic $\kappa_{\nu_n}^{\mathrm{rand}}$ we obtain Trotter-distance bounds, $\Delta_{\nu_n} \le 4.12\,(\kappa_{\nu_n}^{\mathrm{rand}})^{1/4}$ in Kolmogorov distance and $W_1 \le 2.79\,(\kappa_{\nu_n}^{\mathrm{rand}})^{1/3}$ in $1$-Wasserstein distance without third-moment assumptions, and we show that no universal bound with exponent above $1/3$ (Kolmogorov) or $2/3$ ($W_1$) holds in the Rotar class. Anscombe-type oscillation on the variance clock extends the result to dependent random indices and stopping times without Feller's condition. The core operator-theoretic and metric bounds are machine-checked in Lean~4, and three examples illustrate non-Feller mixtures, random-index separation, and dependent stopping times.
\end{abstract}

\maketitle

\input{sections/01_intro}
\input{sections/02_setup}
\input{sections/03_main_results}
\input{sections/04_proofs}

\appendix
\input{sections/05_appendix}

\bibliographystyle{plain}
\bibliography{../literature/references}

\end{document}

%% file: preamble.tex
\input{glyphtounicode}
\usepackage[utf8]{inputenc}
\usepackage[T1]{fontenc}
\usepackage{lmodern}
\usepackage{microtype}
\usepackage{amsmath,amssymb,amsthm,mathtools}
\usepackage{bm}
\usepackage{graphicx}
\usepackage{booktabs}
\usepackage{enumitem}
\usepackage[colorlinks=true,linkcolor=blue,citecolor=blue,urlcolor=blue]{hyperref}

\theoremstyle{plain}
\newtheorem{theorem}{Theorem}[section]
\newtheorem{lemma}[theorem]{Lemma}
\newtheorem{proposition}[theorem]{Proposition}

\theoremstyle{definition}
\newtheorem{definition}[theorem]{Definition}
\newtheorem{assumption}{Assumption}

\theoremstyle{remark}
\newtheorem{remark}[theorem]{Remark}
\newtheorem{example}[theorem]{Example}

\newcommand{\PP}{\mathbb{P}}
\newcommand{\EE}{\mathbb{E}}
\newcommand{\Var}{\mathrm{Var}}

\newcommand{\RR}{\mathbb{R}}
\newcommand{\NN}{\mathbb{N}}
\newcommand{\ind}{\mathbf{1}}

%% file: sections/01_intro.tex
\section{Introduction}
\label{sec:intro}

Since the foundational work of Robbins~\cite{robbins1948asymptotic} (see Gut~\cite{gut2009stopped} for a comprehensive monograph), limit theorems for sums of a random number of independent random variables have played a central role in probability theory, insurance risk modeling, queueing theory, and sequential statistics. When the summands $(X_j)_{j \ge 1}$ are independent with zero means and finite variances $\sigma_j^2 := \Var(X_j) \in (0,\infty)$, the classical central limit theorem (CLT) of Lindeberg~\cite{lindeberg1922neue} and Feller---as well as classical quantitative rate theorems of Berry--Esseen type~\cite{berry1941accuracy,esseen1942liapounoff}---relies on asymptotic infinitesimality of individual normalized summands (or finite third moments).

In the non-classical setting (in the sense of Zolotarev~\cite{zolotarev1984probability}), Rotar~\cite{rotar1975generalization,rotar1997probability} (see also Shiryaev~\cite[Ch.~III, \S4, Theorem~1]{shiryaev1996probability}) introduced a strictly weaker condition based on the weighted $L^1$-distance between each summand's distribution function $F_j$ and the matching normal distribution function $\Phi_j(x) := \Phi(x/\sigma_j)$:
\begin{equation}
\label{eq:rotar_nonrandom_intro}
\lim_{m \to \infty} \frac{1}{B_m^2} \sum_{j=1}^m \int_{|u| > \varepsilon B_m} |u|\,\big|F_j(u) - \Phi_j(u)\big|\,du = 0 \qquad \text{for every } \varepsilon > 0,
\end{equation}
where $B_m^2 := \sum_{j=1}^m \sigma_j^2$. Remarkably, Rotar's condition~\eqref{eq:rotar_nonrandom_intro} does not require asymptotic infinitesimality, yet remains sufficient (and necessary under Feller's condition) for the CLT. Textbook expositions~\cite{shiryaev1996probability} of Rotar's theorem rely on characteristic-function estimates; further generalizations and parameter-free formulations for deterministic sums have been developed by Formanov, Sirozhitdinov, and Khusainova~\cite{formanov2022rotar}.

Parallel to Fourier-analytic and ideal-metric methods~\cite{zolotarev1984probability}, Trotter~\cite{trotter1959elementary} introduced an elementary operator-theoretic proof of the classical CLT via the convolution contraction $(T_X f)(y) = \EE[f(y+X)]$ on $C_B(\RR)$. This framework was developed into a quantitative probability pseudometric $d_T(X,Y;f) = \|T_X f - T_Y f\|_\infty$ by Cioczek and Szynal~\cite{cioczek1987convergence}, who obtained Trotter-operator convergence rates in the classical deterministic CLT without higher moment assumptions (using truncated variance-type quantities under asymptotic infinitesimality rather than Rotar's non-classical integral~\eqref{eq:rotar_nonrandom_intro}), and was subsequently extended to random-sum limit theorems by Hung and coauthors~\cite{hung2007probability,hung2009estimations,hung2013trotter}.

The random version of Rotar's theorem was initiated by Hung~\cite{hung2023classical,hung2023rotar}, who extended condition~\eqref{eq:rotar_nonrandom_intro} to randomly indexed sums $S_{\nu_n} = \sum_{j=1}^{\nu_n} X_j$ with $\nu_n$ independent of $(X_j)_{j \ge 1}$. In these works convergence in distribution is obtained through a characteristic-function estimate for the Rotar integral (Theorem~5.4 in~\cite{hung2023classical}, Theorem~3.1 in~\cite{hung2023rotar}) and, for the Lindeberg case in the array setting of~\cite{hung2023classical}, through Zolotarev's distance $\zeta_3$ (Theorem~5.1 there). In~\cite[Theorems~3.2--3.3]{hung2023rotar} the author also obtained order-of-approximation estimates for smooth test functions by a Lindeberg--Trotter argument (Taylor expansion and one integration by parts). Those estimates are stated under hypotheses of the form $\sum_{j \le n}(\EE|X_j| + \EE|X_j^*| + 2\sigma_j^2) \le M_1$ and $\sum_{j \le n}(\EE|X_j| + \EE|X_j^*|) \le M_2$ with constants independent of $n$. Since $\EE|X_j^*| = \sigma_j\sqrt{2/\pi}$, such bounds force $\sum_j \sigma_j < \infty$, hence $\sup_n B_n < \infty$, which is not compatible with the standing assumption $B_n \to \infty$. Moreover, the estimates there concern smooth test functions and not the Kolmogorov or Wasserstein distances. The present paper continues this line of work in a form that avoids these restrictions: the normalization $\sum_{j \le m} \sigma_j^2 / B_m^2 = 1$ replaces any uniform bound, and the convergence itself is proved without characteristic functions. We also use the dimensionally consistent weight $B_m^{-2}$ in the Rotar integral; it is what the substitution $x = u/B_m$ produces from the array form of Rotar's condition in~\cite{hung2023classical}.

\subsection*{Main contributions}
The purpose of this paper is to give a non-Fourier proof of the sufficiency part of the random Rotar CLT (self-contained for independent random indices), together with explicit quantitative bounds in the Trotter, Kolmogorov, and $1$-Wasserstein metrics that require no uniform bound on the variance sums. Using Rotar's scale-invariant $B_m^{-2}$ normalization~\eqref{eq:rotar_nonrandom_intro} on $C_B^2(\RR)$ and $C_B^3(\RR)$, we establish the following results:
\begin{enumerate}[label=(\roman*)]
    \item \textbf{Non-Fourier Trotter-operator proof without uniform moment-sum bounds:} By applying Lebesgue--Stieltjes integration by parts once to the second-order Taylor remainder of $T_{X_j/B_m} g - T_{X_j^*/B_m} g$ (Lemma~\ref{lem:ibp_trotter}) and combining it with the global variance bound $\int_{\RR} |u|\,|F_j(u)-\Phi_j(u)|\,du \le \sigma_j^2$ (Lemma~\ref{lem:rotar_global_bound}), the bulk variance ratios sum identically to $\sum_{j=1}^m \sigma_j^2 / B_m^2 = 1$ for arbitrary growing variance sums $B_m \to \infty$, so that neither a uniform bound on $\sum \sigma_j^2$ nor on first absolute moments is needed.
    \item \textbf{Parameter-free Rotar characteristic:} We introduce the dimensionless characteristic $\kappa_{\nu_n}^{\mathrm{rand}} \in [0,1]$, prove its equivalence to the $\varepsilon$-family $\mathcal{R}_{\nu_n}^{\mathrm{rand}}(\varepsilon) \to 0$ (Lemma~\ref{lem:equiv_char}), and obtain non-asymptotic Trotter-distance bounds on $C_B^2(\RR)$ and $C_B^3(\RR)$ (Theorem~\ref{thm:trotter_rate}).
    \item \textbf{Kolmogorov and Wasserstein bounds, and exponent barriers:} Using an explicit degree-$7$ $C_B^3(\RR)$ cutoff and Gaussian convolution smoothing (Lemma~\ref{lem:smoothing}), we derive non-asymptotic bounds in the Kolmogorov uniform metric $\Delta_{\nu_n}$ and the $1$-Wasserstein metric $W_1$, including an unconditional bound $W_1 \le 2.79\,(\kappa_{\nu_n}^{\mathrm{rand}})^{1/3}$ requiring no third-moment assumption (Theorem~\ref{thm:kolmogorov_wasserstein_rates}). We also prove sharpness of $O(\Lambda_m)$ on $C_B^3(\RR)$ and establish lower-bound exponent barriers showing that in the general Rotar class no universal bound $\Delta \le C\kappa^\alpha$ can hold with $\alpha > 1/3$ nor $W_1 \le C\kappa^\beta$ with $\beta > 2/3$ (Proposition~\ref{prop:lower_bounds}).
    \item \textbf{Variance-clock Anscombe condition without Feller's condition:} Combining our deterministic Trotter-operator CLT with the R\'enyi--Guia\c{s}u mixing scheme~\cite{anscombe1952large,renyi1958mixing,guiasu1971asymptotic}, we verify an Anscombe-type transfer condition on the intrinsic variance clock $B_{\nu_n}^2 / B_{k_n}^2 \xrightarrow{p} \tau > 0$ using Kolmogorov's maximal inequality (Theorem~\ref{thm:anscombe_rotar}), allowing dependent random indices and stopping times even when Feller's condition and classical index-ratio Anscombe conditions ($\nu_n / k_n \xrightarrow{p} \tau$) fail.
    \item \textbf{Non-classical and genuinely random-index separation examples:} We construct a non-Feller, non-Lindeberg mixture sequence with numerically exact Kolmogorov distance evaluation (Example~\ref{ex:nonfeller}), a genuinely random-index sequence where deterministic Rotar fails ($\limsup_{m\to\infty}\kappa_m > 0$) yet $\kappa_{\nu_n}^{\mathrm{rand}} \to 0$ (Example~\ref{ex:sparse_random}), and a non-Feller dependent stopping-time example with a genuinely random variance ratio $\tau \in \{1, 2\}$ (Example~\ref{ex:stopping_time}).
\end{enumerate}

Throughout this paper, we focus on the \emph{sufficiency} direction and quantitative bounds via the Trotter-operator method; the converse (necessity of Rotar's condition under Feller's condition, which is classical in the deterministic setting~\cite{rotar1975generalization} via characteristic functions) is outside the non-Fourier scope of the present work.

In addition, the core operator-theoretic and bound results of Sections~\ref{sec:setup}--\ref{sec:main}---specifically Lemmas~\ref{lem:rotar_global_bound}--\ref{lem:ibp_trotter} and~\ref{lem:smoothing}, together with Theorems~\ref{thm:trotter_rate} and~\ref{thm:kolmogorov_wasserstein_rates} (8 top-level theorems, including the unconditional $W_1$ bound in $\kappa_{\nu_n}^{\mathrm{rand}}$)---have been formalized and machine-checked using the Lean~4 toolchain \texttt{leanprover/lean4:v4.36.0} and \texttt{mathlib4} commit \texttt{fc4f59e} (tag \texttt{v4.36.0}) with zero unproven placeholders (\texttt{sorry}); Proposition~\ref{prop:lower_bounds}, Theorem~\ref{thm:anscombe_rotar}, and Examples~\ref{ex:nonfeller}--\ref{ex:stopping_time} are proved analytically in this manuscript and are not part of the Lean formalization (see Remark~\ref{rem:formal_verification}).

%% file: sections/02_setup.tex
\section{Problem Setup and Assumptions}
\label{sec:setup}

Throughout this paper, all random variables are defined on a common probability space $(\Omega, \mathcal{F}, \PP)$, with expectation $\EE[\cdot]$ and variance $\Var(\cdot)$. Let $\NN := \{1, 2, \dots\}$.

\begin{assumption}[Independent summands]
\label{assump:summands}
Let $(X_j)_{j \ge 1}$ be a sequence of mutually independent real-valued random variables on $(\Omega, \mathcal{F}, \PP)$ such that for every $j \ge 1$,
\[
\EE[X_j] = 0 \qquad \text{and} \qquad \sigma_j^2 := \Var(X_j) = \EE[X_j^2] \in (0, \infty).
\]
Denote $F_j(x) := \PP(X_j \le x)$ for $x \in \RR$. For each $m \in \NN$, set
\[
S_m := \sum_{j=1}^m X_j, \qquad B_m^2 := \sum_{j=1}^m \sigma_j^2 > 0, \qquad B_m := \sqrt{B_m^2}.
\]
\end{assumption}

\begin{assumption}[Gaussian comparison sequence and random indices]
\label{assump:random_index}
Let $(X_j^*)_{j \ge 1}$ be a sequence of mutually independent Gaussian random variables with $X_j^* \sim \mathcal{N}(0, \sigma_j^2)$ and cumulative distribution function $\Phi_j(x) := \Phi(x/\sigma_j)$, where $\Phi$ denotes the cumulative distribution function of a standard normal random variable $X^* \sim \mathcal{N}(0, 1)$. Let $(\nu_n)_{n \ge 1}$ be a sequence of $\NN$-valued random variables such that, for each $n \ge 1$, $\nu_n$ is independent of $(X_j)_{j \ge 1}$.
\end{assumption}

\begin{remark}[Non-asymptotic bounds versus asymptotic divergence conditions]
\label{rem:nonasymptotic_scope}
Assumptions~\ref{assump:summands} and~\ref{assump:random_index} impose \emph{no} asymptotic divergence conditions on $B_m$ or $\nu_n$: every quantitative inequality in Lemma~\ref{lem:equiv_char}, Theorem~\ref{thm:trotter_rate}(a)--(c), and Theorem~\ref{thm:kolmogorov_wasserstein_rates} holds non-asymptotically for each fixed $n \in \NN$ (including degenerate indices $\nu_n \equiv m$ and single-variable cases $m = 1$, as in Proposition~\ref{prop:lower_bounds}(b), matching the Lean~4 structure \texttt{RotarSetup}). Even the asymptotic CLT assertion $S_{\nu_n}/B_{\nu_n} \xrightarrow{d} \mathcal{N}(0, 1)$ in Theorem~\ref{thm:trotter_rate} requires only $\kappa_{\nu_n}^{\mathrm{rand}} \to 0$. The familiar divergence conditions $B_m \to \infty$ (as $m \to \infty$) and $\nu_n \xrightarrow{p} \infty$ (as $n \to \infty$, which together imply $B_{\nu_n} \xrightarrow{p} \infty$) are invoked only when deducing $\kappa_{\nu_n}^{\mathrm{rand}} \to 0$ from deterministic decay $\kappa_m \to 0$ (Examples~\ref{ex:nonfeller}--\ref{ex:sparse_random}) or in the Anscombe--R\'enyi transfer theorem (Theorem~\ref{thm:anscombe_rotar}, where $B_{k_n} \to \infty$ is stated explicitly). Moreover, the random sum and random variance sum
\begin{align*}
S_{\nu_n}(\omega) &:= \sum_{j=1}^{\nu_n(\omega)} X_j(\omega) = \sum_{m=1}^{\infty} \ind_{\{\nu_n = m\}}(\omega) S_m(\omega), \\
B_{\nu_n}^2(\omega) &:= \sum_{j=1}^{\nu_n(\omega)} \sigma_j^2 = \sum_{m=1}^{\infty} \ind_{\{\nu_n = m\}}(\omega) B_m^2
\end{align*}
are $\mathcal{F}$-measurable as countable sums of $\mathcal{F}$-measurable functions, with $B_{\nu_n} > 0$ everywhere on $\Omega$.
\end{remark}

\subsection{Function spaces, Trotter operator, and Trotter distance}

Let $C_B(\RR)$ denote the Banach space of all real-valued, bounded, uniformly continuous functions on $\RR$ equipped with the supremum norm $\|f\|_\infty := \sup_{y \in \RR} |f(y)|$. For $r \in \NN$, define
\[
C_B^r(\RR) := \big\{ f \in C_B(\RR) : f^{(k)} \in C_B(\RR) \text{ for all } 1 \le k \le r \big\}.
\]
For any $g \in C_B(\RR)$ and $\delta > 0$, the modulus of continuity of $g$ is
\[
\omega(g; \delta) := \sup_{|u - v| \le \delta} |g(u) - g(v)|.
\]
Since $g$ is uniformly continuous and bounded, $\omega(g; \delta)$ is non-decreasing in $\delta$, bounded by $2\|g\|_\infty$, and satisfies $\lim_{\delta \to 0^+} \omega(g; \delta) = 0$.

\begin{definition}[Trotter operator and Trotter distance~\cite{trotter1959elementary,hung2007probability}]
\label{def:trotter}
For any real-valued random variable $X$, the \emph{Trotter operator} $T_X : C_B(\RR) \to C_B(\RR)$ is defined by
\[
(T_X f)(y) := \EE[f(y + X)] = \int_{\RR} f(y + x)\,dF_X(x), \qquad y \in \RR,\ f \in C_B(\RR).
\]
For two real-valued random variables $X, Y$ and $f \in C_B(\RR)$, the \emph{Trotter distance} between $X$ and $Y$ with respect to $f$ is
\[
d_T(X, Y; f) := \|T_X f - T_Y f\|_\infty = \sup_{t \in \RR} \big| \EE[f(X + t)] - \EE[f(Y + t)] \big|.
\]
\end{definition}

We collect the standard algebraic and analytical properties of $T_X$ and $d_T$ (see~\cite{trotter1959elementary,hung2013trotter}); for completeness we verify the derivative preservation and telescoping properties explicitly in Section~\ref{sec:proofs}:
\begin{enumerate}[label=(\alph*)]
    \item $T_X$ is a positive linear contraction on $C_B(\RR)$: $\|T_X f\|_\infty \le \|f\|_\infty$.
    \item If $X_1, \dots, X_m$ are independent, then $T_{X_1 + \dots + X_m} = T_{X_1} \circ \dots \circ T_{X_m}$, and the operators commute.
    \item If $f \in C_B^r(\RR)$, then $T_X f \in C_B^r(\RR)$ with $(T_X f)^{(k)} = T_X (f^{(k)})$, hence $\|(T_X f)^{(k)}\|_\infty \le \|f^{(k)}\|_\infty$ and $\omega((T_X f)^{(k)}; \delta) \le \omega(f^{(k)}; \delta)$ for all $1 \le k \le r$ and $\delta > 0$.
    \item $d_T(\cdot, \cdot; f)$ is a probability pseudometric for each $f \in C_B(\RR)$, and $\lim_{n \to \infty} d_T(W_n, X^*; f) = 0$ for all $f \in C_B^3(\RR)$ implies $W_n \xrightarrow{d} X^*$.
\end{enumerate}

\subsection{Random Rotar characteristics}

Notice that for each $j \ge 1$, the distribution function $F_j$ has at most countably many discontinuities, so $|F_j(u) - \Phi_j(u)|$ agrees Lebesgue-a.e.\ with $|\PP(X_j < u) - \Phi_j(u)|$.

\begin{definition}[Truncated and parameter-free Rotar characteristics]
\label{def:rotar_chars}
Under Assumptions~\ref{assump:summands} and~\ref{assump:random_index}, for $m \in \NN$ and $\varepsilon > 0$, define the non-random truncated Rotar characteristic
\begin{equation}
\label{eq:rotar_m}
\mathcal{R}_m(\varepsilon) := \frac{1}{B_m^2} \sum_{j=1}^m \int_{|u| > \varepsilon B_m} |u|\,\big|F_j(u) - \Phi_j(u)\big|\,du,
\end{equation}
and the parameter-free Rotar characteristic
\begin{equation}
\label{eq:kappa_m}
\kappa_m := \frac{1}{B_m^2} \sum_{j=1}^m \int_{-\infty}^{\infty} |u| \min\!\left(\frac{|u|}{B_m},\, 1\right) \big|F_j(u) - \Phi_j(u)\big|\,du.
\end{equation}
Their random-index expectations are defined by
\begin{align*}
\mathcal{R}_{\nu_n}^{\mathrm{rand}}(\varepsilon) &:= \EE[\mathcal{R}_{\nu_n}(\varepsilon)] = \sum_{m=1}^{\infty} \PP(\nu_n = m)\,\mathcal{R}_m(\varepsilon), \\
\kappa_{\nu_n}^{\mathrm{rand}} &:= \EE[\kappa_{\nu_n}] = \sum_{m=1}^{\infty} \PP(\nu_n = m)\,\kappa_m.
\end{align*}
We say that $(X_j)_{j \ge 1}$ satisfies the \emph{random Rotar condition} with respect to $(\nu_n)_{n \ge 1}$ if
\begin{equation}
\label{eq:random_rotar_cond}
\lim_{n \to \infty} \mathcal{R}_{\nu_n}^{\mathrm{rand}}(\varepsilon) = 0 \qquad \text{for every } \varepsilon > 0.
\end{equation}
\end{definition}

Observe that~\eqref{eq:rotar_m} uses the dimensionless weight $B_m^{-2}$, which matches the units of $\int |u|\,du$ and is obtained from the array form of Rotar's condition~\cite{hung2023classical} by the substitution $x = u/B_m$. Finally, we denote the Kolmogorov uniform distance and the $1$-Wasserstein distance between a random variable $W$ and $X^* \sim \mathcal{N}(0, 1)$ by
\begin{align*}
\Delta(W, X^*) &:= \sup_{x \in \RR} \big|\PP(W \le x) - \Phi(x)\big|, \\
W_1(W, X^*) &:= \sup_{g \in \mathrm{Lip}(1)} \big|\EE[g(W)] - \EE[g(X^*)]\big|,
\end{align*}
where $\mathrm{Lip}(1) := \{g : \RR \to \RR : |g(u) - g(v)| \le |u - v| \text{ for all } u, v \in \RR\}$ (defined whenever $\EE|W| < \infty$), and we abbreviate $\Delta_{\nu_n} := \Delta(S_{\nu_n}/B_{\nu_n}, X^*)$.

%% file: sections/03_main_results.tex
\section{Main Results}
\label{sec:main}

We begin with two foundational lemmas showing that the Rotar integrals are universally bounded by the variance normalization and that the parameter-free characteristic $\kappa_{\nu_n}^{\mathrm{rand}}$ is equivalent to the random Rotar condition~\eqref{eq:random_rotar_cond}.

\begin{lemma}[Global variance bound]
\label{lem:rotar_global_bound}
Let $X$ be a real-valued random variable with $\EE[X] = 0$ and $\sigma^2 := \Var(X) \in (0, \infty)$, and let $F_X(u) := \PP(X \le u)$ and $\Phi_\sigma(u) := \Phi(u/\sigma)$. Then
\begin{equation}
\label{eq:global_l1_bound}
\int_{-\infty}^{\infty} |u|\,\big|F_X(u) - \Phi_\sigma(u)\big|\,du \le \sigma^2.
\end{equation}
Consequently, under Assumptions~\ref{assump:summands} and~\ref{assump:random_index}, for every $m \in \NN$, $n \in \NN$, and $\varepsilon > 0$,
\[
0 \le \mathcal{R}_m(\varepsilon) \le 1, \qquad 0 \le \kappa_m \le 1, \qquad 0 \le \mathcal{R}_{\nu_n}^{\mathrm{rand}}(\varepsilon) \le 1, \qquad 0 \le \kappa_{\nu_n}^{\mathrm{rand}} \le 1.
\]
\end{lemma}

\begin{lemma}[Equivalence of Rotar characteristics and relation to Lindeberg's condition]
\label{lem:equiv_char}
Under Assumptions~\ref{assump:summands} and~\ref{assump:random_index}, for every $m \in \NN$, $n \in \NN$, and $\varepsilon \in (0, 1]$,
\begin{equation}
\label{eq:equiv_ineq}
\begin{aligned}
\varepsilon\,\mathcal{R}_m(\varepsilon) &\le \kappa_m \le \varepsilon + \mathcal{R}_m(\varepsilon), \\
\varepsilon\,\mathcal{R}_{\nu_n}^{\mathrm{rand}}(\varepsilon) &\le \kappa_{\nu_n}^{\mathrm{rand}} \le \varepsilon + \mathcal{R}_{\nu_n}^{\mathrm{rand}}(\varepsilon).
\end{aligned}
\end{equation}
In particular, $\lim_{n \to \infty} \kappa_{\nu_n}^{\mathrm{rand}} = 0$ if and only if the random Rotar condition~\eqref{eq:random_rotar_cond} holds. Moreover, if the random Lindeberg condition holds, i.e., for every $\varepsilon > 0$,
\[
\lim_{n \to \infty} \EE\!\left[\frac{1}{B_{\nu_n}^2} \sum_{j=1}^{\nu_n} \int_{|u| > \varepsilon B_{\nu_n}} u^2\,dF_j(u)\right] = 0,
\]
then $\lim_{n \to \infty} \mathcal{R}_{\nu_n}^{\mathrm{rand}}(\varepsilon) = 0$ for all $\varepsilon > 0$, and hence $\lim_{n \to \infty} \kappa_{\nu_n}^{\mathrm{rand}} = 0$.
\end{lemma}

The key technical tool for the Trotter-operator proof of the Rotar CLT is the following integration-by-parts representation.

\begin{lemma}[Integration-by-parts Trotter bound for one summand]
\label{lem:ibp_trotter}
Let $X$ be a real-valued random variable with $\EE[X] = 0$, $\sigma^2 := \Var(X) \in (0, \infty)$, and $X^* \sim \mathcal{N}(0, \sigma^2)$. Let $a > 0$, and set $Y := X/a$ and $Y^* := X^*/a$. For any $g \in C_B^2(\RR)$ and every $t \in \RR$,
\begin{equation}
\label{eq:ibp_exact}
(T_Y g)(t) - (T_{Y^*} g)(t) = -\int_{-\infty}^{\infty} \big(g'(t + x) - g'(t) - g''(t)x\big)\big(F_Y(x) - F_{Y^*}(x)\big)\,dx.
\end{equation}
Consequently:
\begin{enumerate}[label=(\alph*)]
    \item For every $g \in C_B^2(\RR)$ and $\varepsilon > 0$,
    \begin{multline*}
    \|T_Y g - T_{Y^*} g\|_\infty \le \omega(g''; \varepsilon)\,\frac{\sigma^2}{a^2} \\
    + \left(\frac{2\|g'\|_\infty}{\varepsilon} + \|g''\|_\infty\right)\frac{1}{a^2}\int_{|u| > \varepsilon a} |u|\,\big|F_X(u) - \Phi_\sigma(u)\big|\,du.
    \end{multline*}
    \item For every $g \in C_B^3(\RR)$,
    \begin{multline*}
    \|T_Y g - T_{Y^*} g\|_\infty \le \max\!\left(2\|g'\|_\infty + \|g''\|_\infty,\, \frac{1}{2}\|g'''\|_\infty\right) \\
    \times \frac{1}{a^2} \int_{-\infty}^{\infty} |u| \min\!\left(\frac{|u|}{a},\, 1\right)\big|F_X(u) - \Phi_\sigma(u)\big|\,du.
    \end{multline*}
    \item If $\rho^*(X) := \int_{-\infty}^{\infty} u^2\,|F_X(u) - \Phi_\sigma(u)|\,du < \infty$, then for every $g \in C_B^3(\RR)$,
    \[
    \|T_Y g - T_{Y^*} g\|_\infty \le \frac{1}{2}\|g'''\|_\infty\,\frac{\rho^*(X)}{a^3}.
    \]
\end{enumerate}
\end{lemma}

Applying Trotter's telescoping decomposition together with Lemma~\ref{lem:ibp_trotter} yields our first main theorem: a proof of the random Rotar CLT that does not use characteristic functions, together with explicit Trotter-distance bounds that require no uniform bound on $\sum_{j=1}^n \sigma_j^2$.

\begin{theorem}[Trotter-distance bounds and a characteristic-function-free proof of the random Rotar CLT]
\label{thm:trotter_rate}
Suppose Assumptions~\ref{assump:summands} and~\ref{assump:random_index} hold. Then for every $n \in \NN$:
\begin{enumerate}[label=(\alph*)]
    \item For every $f \in C_B^2(\RR)$ and $\varepsilon > 0$,
    \begin{equation}
    \label{eq:dt_bound_cb2}
    d_T\!\left(\frac{S_{\nu_n}}{B_{\nu_n}},\, X^*;\, f\right) \le \omega(f''; \varepsilon) + \left(\frac{2\|f'\|_\infty}{\varepsilon} + \|f''\|_\infty\right) \mathcal{R}_{\nu_n}^{\mathrm{rand}}(\varepsilon).
    \end{equation}
    \item For every $f \in C_B^3(\RR)$,
    \begin{equation}
    \label{eq:dt_bound_kappa}
    d_T\!\left(\frac{S_{\nu_n}}{B_{\nu_n}},\, X^*;\, f\right) \le \max\!\left(2\|f'\|_\infty + \|f''\|_\infty,\, \frac{1}{2}\|f'''\|_\infty\right) \kappa_{\nu_n}^{\mathrm{rand}}.
    \end{equation}
    \item If $\rho_j^* := \int_{-\infty}^{\infty} u^2\,|F_j(u) - \Phi_j(u)|\,du < \infty$ for all $j \ge 1$, set $\Lambda_m := B_m^{-3}\sum_{j=1}^m \rho_j^*$ and assume $\Lambda_{\nu_n} := \EE[\Lambda_{\nu_n}] < \infty$. Then for every $f \in C_B^3(\RR)$,
    \begin{equation}
    \label{eq:dt_bound_pseudo}
    d_T\!\left(\frac{S_{\nu_n}}{B_{\nu_n}},\, X^*;\, f\right) \le \frac{1}{2}\|f'''\|_\infty\,\Lambda_{\nu_n}.
    \end{equation}
\end{enumerate}
In particular, if~\eqref{eq:random_rotar_cond} holds (equivalently $\kappa_{\nu_n}^{\mathrm{rand}} \to 0$), then $\frac{S_{\nu_n}}{B_{\nu_n}} \xrightarrow{d} X^* \sim \mathcal{N}(0, 1)$ as $n \to \infty$.
\end{theorem}

To translate the operator bounds of Theorem~\ref{thm:trotter_rate} into classical probability metrics without invoking Fourier smoothing inequalities, we establish the following deterministic smoothing lemma.

\begin{lemma}[Trotter-to-Kolmogorov and Trotter-to-Wasserstein smoothing]
\label{lem:smoothing}
Let $\psi_7 : \RR \to [0, 1]$ be defined by $\psi_7(u) = 1$ for $u \le 0$, $\psi_7(u) = 0$ for $u \ge 1$, and
\[
\psi_7(u) := 1 - 35u^4 + 84u^5 - 70u^6 + 20u^7, \qquad u \in (0, 1).
\]
Then $\psi_7 \in C_B^3(\RR)$ with $\|\psi_7'\|_\infty = 35/16 = 2.1875$, $\|\psi_7''\|_\infty < 7.514$, and $\|\psi_7'''\|_\infty = 105/2 = 52.5$. Setting $f_{0, h}(y) := \psi_7(y/h)$ for $h > 0$, we have for any real-valued random variable $W$,
\begin{equation}
\label{eq:smooth_kolm}
\Delta(W, X^*) \le d_T(W, X^*; f_{0, h}) + \frac{h}{\sqrt{2\pi}}.
\end{equation}
Furthermore, if $\EE|W| < \infty$, then for any $h > 0$,
\begin{equation}
\label{eq:smooth_wass}
W_1(W, X^*) \le \sup_{g \in \mathrm{Lip}(1)} \big|\EE[g_h(W)] - \EE[g_h(X^*)]\big| + 2h\sqrt{\frac{2}{\pi}},
\end{equation}
where $g_h(y) := \EE[g(y + h X^*)] \in C^\infty(\RR)$ satisfies $\|g_h'\|_\infty \le 1$, $\|g_h''\|_\infty \le \frac{\sqrt{2/\pi}}{h}$, and $\|g_h'''\|_\infty \le \frac{4 e^{-1/2}}{\sqrt{2\pi}\,h^2}$.
\end{lemma}

Combining Theorem~\ref{thm:trotter_rate} with Lemma~\ref{lem:smoothing} yields explicit, non-Fourier bounds in the Kolmogorov and $1$-Wasserstein metrics.

\begin{theorem}[Kolmogorov and Wasserstein bounds]
\label{thm:kolmogorov_wasserstein_rates}
Suppose Assumptions~\ref{assump:summands} and~\ref{assump:random_index} hold. Then for every $n \in \NN$:
\begin{enumerate}[label=(\alph*)]
    \item Unconditionally (without any finite third-moment assumption),
    \begin{equation}
    \label{eq:kolm_kappa}
    \Delta_{\nu_n} \le 4.12\,\big(\kappa_{\nu_n}^{\mathrm{rand}}\big)^{1/4} \qquad \text{and} \qquad W_1\!\left(\frac{S_{\nu_n}}{B_{\nu_n}},\, X^*\right) \le 2.79\,\big(\kappa_{\nu_n}^{\mathrm{rand}}\big)^{1/3}.
    \end{equation}
    Moreover, tighter constants hold in the small-$\kappa$ regimes:
    \begin{equation}
    \label{eq:kolm_kappa_tight}
    \begin{aligned}
    \Delta_{\nu_n} &\le 2.19\,\big(\kappa_{\nu_n}^{\mathrm{rand}}\big)^{1/4} \qquad (\kappa_{\nu_n}^{\mathrm{rand}} \le 3.4 \times 10^{-3}), \\
    W_1\!\left(\frac{S_{\nu_n}}{B_{\nu_n}},\, X^*\right) &\le 2.03\,\big(\kappa_{\nu_n}^{\mathrm{rand}}\big)^{1/3} \qquad (\kappa_{\nu_n}^{\mathrm{rand}} \le 0.059).
    \end{aligned}
    \end{equation}
    \item If $\Lambda_{\nu_n} := \EE\!\left[B_{\nu_n}^{-3}\sum_{j=1}^{\nu_n} \rho_j^*\right] < \infty$, then
    \begin{equation}
    \label{eq:kolm_wass_pseudo}
    \Delta_{\nu_n} \le 2.00\,\Lambda_{\nu_n}^{1/4} \qquad \text{and} \qquad W_1\!\left(\frac{S_{\nu_n}}{B_{\nu_n}},\, X^*\right) \le 2.03\,\Lambda_{\nu_n}^{1/3}.
    \end{equation}
\end{enumerate}
\end{theorem}

\begin{remark}[Sharpness on $C_B^3(\RR)$, smoothing gap, and independent-index reduction]
\label{rem:sharpness_tradeoff}
In the special case where $\EE|X_j|^3 < \infty$, integrating by parts yields $\rho_j^* \le \frac{1}{3}(\EE|X_j|^3 + \EE|X_j^*|^3)$, so~\eqref{eq:dt_bound_pseudo} recovers the sharp $O(\EE[B_{\nu_n}^{-3}\sum_{j=1}^{\nu_n} \EE|X_j|^3])$ rate in $d_T(\cdot, \cdot; f)$ for $f \in C_B^3(\RR)$ (see Proposition~\ref{prop:lower_bounds}(a), and equivalently in Zolotarev's $\zeta_3$ ideal metric~\cite{zolotarev1984probability}). For i.i.d.\ summands with finite third moment, $\Lambda_{\nu_n} = O(\EE[\nu_n^{-1/2}])$. By contrast, the Kolmogorov and $1$-Wasserstein exponents $\Lambda_{\nu_n}^{1/4}$ ($O(n^{-1/8})$ when $\nu_n \asymp n$) and $\Lambda_{\nu_n}^{1/3}$ ($O(n^{-1/6})$) in~\eqref{eq:kolm_wass_pseudo} are \emph{not} sharp relative to the classical Berry--Esseen rate $O(\EE[\nu_n^{-1/2}])$~\cite{berry1941accuracy,esseen1942liapounoff}. Likewise, in the general Rotar class without third-moment control, Proposition~\ref{prop:lower_bounds}(b) establishes exponent barriers $\Delta = \Omega(\kappa^{1/3})$ and $W_1 = \Omega(\kappa^{2/3})$ by concentrating a localized point mass at the origin (creating a jump in $F_r$ while the weight $|u|\min(|u|,1) \asymp u^2$ suppresses $\kappa_1(X_r)$ near $u=0$), whereas for smooth Gaussian-convolved mixtures such as Example~\ref{ex:nonfeller} one observes empirically $\Delta_{\nu_n} \approx 0.12\,\kappa_{\nu_n}^{\mathrm{rand}}$ (linear in $\kappa_{\nu_n}^{\mathrm{rand}}$; cf.\ Figure~\ref{fig:nonfeller_rotar}(a)). Taken together, this contrast between smooth mixtures ($\Delta \asymp \kappa$) and localized atomic perturbations ($\Delta \asymp \kappa^{1/3}$), alongside the intrinsic $C_B^3(\RR)$ smoothing cost ($\|\psi_{7,h}'''\|_\infty \asymp h^{-3}$ and $\|g_h'''\|_\infty \asymp h^{-2}$) yielding our upper bounds $\kappa^{1/4}$ and $\kappa^{1/3}$, explains why determining the optimal worst-case exponents over the Rotar class without characteristic functions or Stein's equation remains open. Finally, we note transparently that under Assumption~\ref{assump:random_index} ($\nu_n$ independent of $(X_j)$), Theorem~\ref{thm:kolmogorov_wasserstein_rates} can alternatively be deduced from the deterministic-index bounds by conditioning on $\nu_n$, applying convexity of $\Delta$ and $W_1$, and using Jensen's inequality for $x \mapsto x^{1/4}$ and $x \mapsto x^{1/3}$; genuinely dependent random indices are treated in Theorem~\ref{thm:anscombe_rotar} below.
\end{remark}

\begin{proposition}[Sharpness and Rotar-class barriers]
\label{prop:lower_bounds}
\leavevmode
\begin{enumerate}[label=(\alph*)]
    \item \emph{Sharpness in $d_T$ on $C_B^3(\RR)$:} Let $(X_j)_{j \ge 1}$ be i.i.d.\ with $\EE[X_1]=0$, $\Var(X_1)=1$, $\EE[X_1^4] < \infty$, and $\EE[X_1^3] \ne 0$. Then for $f(x) := x^3 e^{-x^2/2} \in C_B^3(\RR)$, one has $\Lambda_m = \Theta(m^{-1/2})$ and $d_T(S_m/\sqrt{m}, X^*; f) \ge c\,m^{-1/2}$ for some $c > 0$ and all sufficiently large $m$.
    \item \emph{Lower bound in the Rotar class:} Let $Z \sim \mathcal{N}(0,1)$. For each $r \in (0, 1/2)$, define $X_r := 0$ on $\{|Z| \le r\}$ and $X_r := c_r Z$ on $\{|Z| > r\}$, where $c_r := (1 - \EE[Z^2 \ind_{\{|Z| \le r\}}])^{-1/2}$. Then $\EE[X_r] = 0$, $\Var(X_r) = 1$, and as $r \to 0^+$,
    \[
    \begin{aligned}
    \kappa_1(X_r) &= \Theta(r^3), \\
    \Delta(X_r, Z) &= \Theta(r) = \Theta\!\left(\kappa_1(X_r)^{1/3}\right), \\
    W_1(X_r, Z) &= \Theta(r^2) = \Theta\!\left(\kappa_1(X_r)^{2/3}\right).
    \end{aligned}
    \]
    Consequently, no universal inequality of the form $\Delta(W, X^*) \le C \kappa^\alpha$ with $\alpha > 1/3$ (nor $W_1(W, X^*) \le C \kappa^\beta$ with $\beta > 2/3$) can hold across the Rotar class.
\end{enumerate}
\end{proposition}

\subsection*{Variance-clock Anscombe transfer without Feller's condition}
To position our dependent-index result accurately relative to the random-sum literature~\cite{anscombe1952large,renyi1958mixing,guiasu1971asymptotic,gut2009stopped}, recall what is already established and what must be adapted in the non-classical setting. In the classical R\'enyi--Guia\c{s}u transfer theorem~\cite{renyi1958mixing,guiasu1971asymptotic} (extending Anscombe~\cite{anscombe1952large}; see also Gut~\cite[Ch.~I]{gut2009stopped}), a general sequence $(Y_m)_{m \ge 1}$ satisfies $Y_{\nu_n} \xrightarrow{d} Y$ for dependent random indices $\nu_n$ whenever (i)~$Y_m \xrightarrow{d} Y$ is R\'enyi mixing and (ii)~$(Y_m)$ satisfies Anscombe's uniform-continuity-in-probability condition over index windows $|m - k| \le \delta k$ under an index-ratio law $\nu_n / k_n \xrightarrow{p} \tau > 0$. For normalized non-Feller sums $Y_m = S_m / B_m$, however, index-ratio Anscombe oscillation fails: when $B_{m+1}^2 / B_m^2 = 2$ (as in Example~\ref{ex:nonfeller}), $\nu_n = n + \ind_{\{X_1 > 0\}}$ satisfies $\nu_n / n \to 1$, yet $|Y_{n+1} - Y_n|$ does not vanish in probability. The contribution of Theorem~\ref{thm:anscombe_rotar} below is therefore twofold: first, we deduce R\'enyi mixing of $S_m / B_m$ under $\kappa_m \to 0$ directly from our non-Fourier Trotter bound (Theorem~\ref{thm:trotter_rate}); second, by replacing index windows with geometric windows on the \emph{variance clock} $B_{\nu_n}^2 / B_{k_n}^2 \xrightarrow{p} \tau > 0$, we verify the required oscillation bound via Kolmogorov's maximal inequality without imposing Feller's condition.

\begin{theorem}[Variance-clock Anscombe--Rotar CLT for dependent random indices]
\label{thm:anscombe_rotar}
Suppose Assumption~\ref{assump:summands} holds with $B_m \to \infty$ and $\kappa_m \to 0$ as $m \to \infty$. Let $\mathcal{F}_\infty := \sigma(X_1, X_2, \dots)$, let $\mathcal{G}$ be any $\sigma$-field independent of $\mathcal{F}_\infty$, and let $(\nu_n)_{n \ge 1}$ be arbitrary $\NN$-valued random variables (not necessarily independent of $(X_j)_{j \ge 1}$) such that
\begin{equation}
\label{eq:anscombe_var_stability}
\frac{B_{\nu_n}^2}{B_{k_n}^2} \xrightarrow{p} \tau \qquad \text{as } n \to \infty,
\end{equation}
for some deterministic sequence $(k_n)_{n \ge 1}$ in $\NN$ with $k_n \to \infty$ and some $\sigma(\mathcal{F}_\infty, \mathcal{G})$-measurable random variable $\tau$ satisfying $\PP(\tau > 0) = 1$. Then
\[
\frac{S_{\nu_n}}{B_{\nu_n}} \xrightarrow{d} X^* \sim \mathcal{N}(0, 1) \qquad \text{as } n \to \infty.
\]
\end{theorem}

\begin{remark}
\label{rem:anscombe_scope}
Feller's condition $\max_{1 \le j \le m} \sigma_j^2 / B_m^2 \to 0$ is not assumed in Theorem~\ref{thm:anscombe_rotar}: the variance-window stability~\eqref{eq:anscombe_var_stability} automatically controls the variance increment $B_{m_n^+(r)}^2 - B_{m_n^-(r)}^2 \le \delta B_{m_n^-(r)}^2$ on each geometric level set $\{a_r B_{k_n}^2 \le B_{\nu_n}^2 \le a_{r+1} B_{k_n}^2\}$. Notice, however, that Theorem~\ref{thm:anscombe_rotar} assumes deterministic $\kappa_m \to 0$ (and hence does not cover sparse-bad-index sequences such as Example~\ref{ex:sparse_random}); unifying dependent indices $\nu_n$ with a purely random Rotar condition $\kappa_{\nu_n}^{\mathrm{rand}} \to 0$ remains an open problem. Conversely, if both independence of $\nu_n$ and~\eqref{eq:anscombe_var_stability} are dropped in a non-Feller sequence, asymptotic normality can fail: for instance, on the sequence $(X_j)$ of Example~\ref{ex:nonfeller} ($\sigma_j^2 = 2^{j-2}$ for $j \ge 2$, $B_m^2 = 2^{m-1}$, $\kappa_m \to 0$), define for each $n \ge 2$ the stopping time $\nu_n := n$ if $X_n > 0$ and $\nu_n := n+1$ if $X_n \le 0$ (so $B_{\nu_n}^2/B_n^2 = 1 + \ind_{\{X_n \le 0\}}$ are i.i.d.\ $\mathrm{Uniform}\{1, 2\}$ and violate~\eqref{eq:anscombe_var_stability}). By independence of $S_{n-1}, X_n, X_{n+1}$ and symmetry of $X_n$,
\[
\begin{aligned}
\EE\!\left[\frac{S_{\nu_n}}{B_{\nu_n}}\right]
&= \left(\frac{\sigma_n}{B_n} - \frac{\sigma_n}{B_{n+1}}\right)\EE\!\left[\frac{X_n}{\sigma_n}\ind_{\{X_n > 0\}}\right] \\
&= \left(\frac{1}{\sqrt{2}} - \frac{1}{2}\right)\frac{\EE|X_n/\sigma_n|}{2} \to \frac{\sqrt{2}-1}{2\sqrt{2\pi}} \approx 0.0826 > 0,
\end{aligned}
\]
whereas $\EE[(S_{\nu_n}/B_{\nu_n})^2] \le \EE[(S_n/B_n)^2] + \EE[(S_{n+1}/B_{n+1})^2] = 2$ ensures uniform integrability; hence $S_{\nu_n}/B_{\nu_n}$ cannot converge in distribution to $\mathcal{N}(0, 1)$.
\end{remark}

Finally, we present three concrete examples illustrating the scope of our main theorems: (i)~a non-Feller, non-Lindeberg sequence (Example~\ref{ex:nonfeller}); (ii)~a genuinely random-index example where the deterministic Rotar CLT fails yet $\kappa_{\nu_n}^{\mathrm{rand}} \to 0$ (Example~\ref{ex:sparse_random}); and (iii)~a dependent stopping-time example satisfying Theorem~\ref{thm:anscombe_rotar} (Example~\ref{ex:stopping_time}).

\begin{example}[Non-Feller, non-Lindeberg random sum satisfying the random Rotar CLT]
\label{ex:nonfeller}
Let $(Z_j)_{j \ge 1}$ be i.i.d.\ $\mathcal{N}(0, 1)$ and $(R_j)_{j \ge 1}$ be i.i.d.\ Rademacher random variables ($\PP(R_j = \pm 1) = 1/2$), mutually independent. Define $\sigma_1^2 := 1$, $\sigma_j^2 := 2^{j-2}$ for $j \ge 2$, $\delta_j := \frac{1}{2j}$ for $j \ge 1$, and set
\[
X_j := \sigma_j \Big(\sqrt{1 - \delta_j^2}\,Z_j + \delta_j R_j\Big), \qquad j \ge 1.
\]
Let $\nu_n := n + P_n$ where $P_n \sim \mathrm{Poisson}(n)$ is independent of $(Z_j, R_j)_{j \ge 1}$. Then:
\begin{enumerate}[label=(\roman*)]
    \item Every $X_j$ is strictly non-Gaussian (a symmetric two-component Gaussian mixture) with $\EE[X_j] = 0$, $\Var(X_j) = \sigma_j^2$, and $B_m^2 = 2^{m-1}$ for all $m \ge 1$.
    \item For every $m \ge 2$, $\max_{1 \le j \le m} \sigma_j^2 / B_m^2 = 1/2$; hence for every $n \ge 2$ (so that $\nu_n \ge 2$ everywhere), the random Feller ratio satisfies
    \[
    \EE\!\left[\frac{1}{B_{\nu_n}^2}\max_{1 \le j \le \nu_n} \sigma_j^2\right] = \frac{1}{2} \not\to 0,
    \]
    and thus both the random Feller and random Lindeberg conditions fail.
    \item Nevertheless, $\int_{\RR} |v|\,|F_{X_j/\sigma_j}(v) - \Phi(v)|\,dv \to 0$ as $j \to \infty$, so $\kappa_m \to 0$ as $m \to \infty$. Since $\kappa_m \in [0, 1]$ and $\nu_n \ge n \to \infty$, we obtain $\kappa_{\nu_n}^{\mathrm{rand}} \to 0$, and hence $S_{\nu_n}/B_{\nu_n} \xrightarrow{d} \mathcal{N}(0,1)$ by Theorem~\ref{thm:trotter_rate} with explicit Kolmogorov bound~\eqref{eq:kolm_kappa} (and~\eqref{eq:kolm_kappa_tight} for all sufficiently large $n$).
\end{enumerate}
\end{example}

\begin{figure}[htbp]
  \centering
  \includegraphics[width=0.95\linewidth]{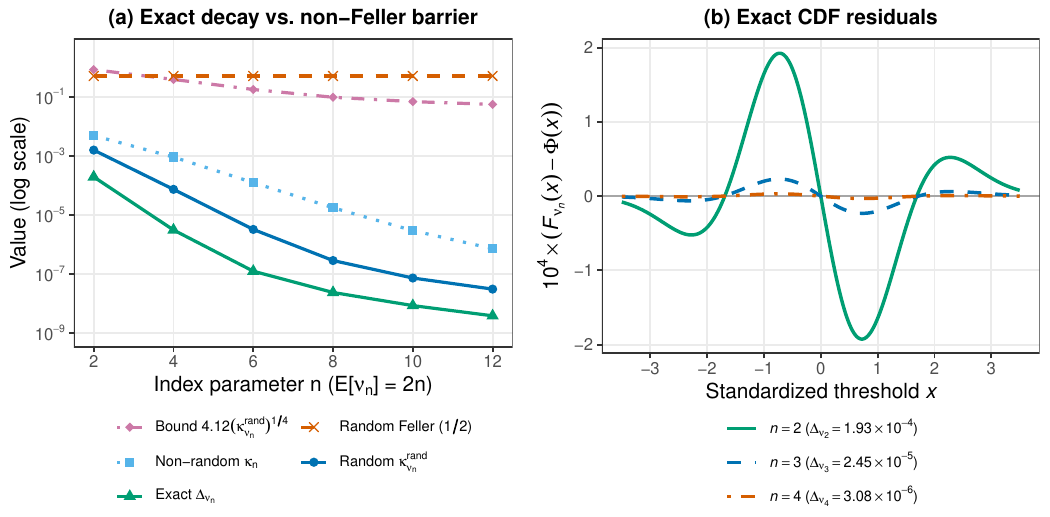}
  \caption{Numerically exact evaluation of Example~\ref{ex:nonfeller} ($\nu_n = n + P_n$ with $P_n \sim \mathrm{Poisson}(n)$), using Fourier-inversion quadrature of the $2^m$-component Gaussian mixture (cross-checked against direct enumeration for $m \le 8$ with error $< 10^{-13}$). \textbf{(a)}~Across $n \in \{2, 4, 6, 8, 10, 12\}$ on a logarithmic scale, the random Feller ratio $\EE[\max_{1 \le j \le \nu_n} \sigma_j^2 / B_{\nu_n}^2]$ remains identically $1/2$, whereas the Theorem~\ref{thm:kolmogorov_wasserstein_rates}(a) bound $4.12\,(\kappa_{\nu_n}^{\mathrm{rand}})^{1/4}$, the deterministic characteristic $\kappa_n$, its random-index expectation $\kappa_{\nu_n}^{\mathrm{rand}}$, and the numerically exact Kolmogorov distance $\Delta_{\nu_n}$ (from $1.93 \times 10^{-4}$ at $n=2$ down to $3.85 \times 10^{-9}$ at $n=12$) decay monotonically. \textbf{(b)}~Numerically exact scaled CDF residuals $10^4\,(F_{\nu_n}(x) - \Phi(x))$ for $n \in \{2, 3, 4\}$.}
  \label{fig:nonfeller_rotar}
\end{figure}

Figure~\ref{fig:nonfeller_rotar} illustrates Example~\ref{ex:nonfeller} by exploiting the $2^m$-component Gaussian-mixture representation $S_m / B_m \,|\, (R_1, \dots, R_m) \sim \mathcal{N}(\mu_m(R), v_m^2)$: because $v_m^2 \ge 3/4$ gives super-exponential tail decay of the characteristic function, $F_m(x) - \Phi(x)$ is evaluated numerically via Fourier-inversion quadrature (cross-checked against direct $2^m$-mixture enumeration up to $m = 8$ with maximum absolute error below $10^{-13}$, avoiding Monte Carlo Kolmogorov--Smirnov sampling floors), contrasting the constant random Feller ratio ($1/2$) against the upper bound $4.12\,(\kappa_{\nu_n}^{\mathrm{rand}})^{1/4}$ and the rapid numerically exact decay of $\kappa_n$, $\kappa_{\nu_n}^{\mathrm{rand}}$, and $\Delta_{\nu_n}$.

In Example~\ref{ex:nonfeller}, the deterministic characteristic $\kappa_m$ already vanishes as $m \to \infty$, so randomization plays only a passive role. The next two examples show genuinely random-index phenomena: Example~\ref{ex:sparse_random} separates the random Rotar condition from the deterministic Rotar CLT (for an independent index $\nu_n$), while Example~\ref{ex:stopping_time} applies Theorem~\ref{thm:anscombe_rotar} to a stopping time $\nu_n$ that depends directly on the summands $(X_j)_{j \ge 1}$.

\begin{example}[Genuinely random-index separation: deterministic Rotar fails, random Rotar holds]
\label{ex:sparse_random}
Define the sparse index set $\mathcal{M} := \{m_k := 2^k : k \ge 2\}$ and construct independent mean-zero random variables $(X_j)_{j \ge 1}$ recursively as follows:
\begin{itemize}
    \item For $j \notin \mathcal{M} \cup \{m_k + 1 : k \ge 2\}$, set $X_j \sim \mathcal{N}(0, 1)$ ($\sigma_j^2 = 1$).
    \item At each $j = m_k = 2^k$ ($k \ge 2$), set $X_{m_k} := \sigma_{m_k} R_k$ where $R_k$ is Rademacher ($\PP(R_k = \pm 1) = 1/2$) and $\sigma_{m_k}^2 := B_{m_k - 1}^2$, so that $\sigma_{m_k}^2 / B_{m_k}^2 = 1/2$.
    \item At each $j = m_k + 1$ ($k \ge 2$), set $X_{m_k + 1} \sim \mathcal{N}(0, \sigma_{m_k + 1}^2)$ with $\sigma_{m_k + 1}^2 := k B_{m_k}^2$, so that $B_{m_k + 1}^2 = (k+1) B_{m_k}^2$.
\end{itemize}
Let $\nu_n \sim \mathrm{Uniform}\{n, n+1, \dots, 2n-1\}$ be independent of $(X_j)_{j \ge 1}$. Then:
\begin{enumerate}[label=(\roman*)]
    \item \emph{Deterministic Rotar fails:} For every $k \ge 2$,
    \[
    \kappa_{m_k} \ge c_0 := \frac{1}{2}\int_{\RR} |v|\min\!\left(\frac{|v|}{\sqrt{2}},\, 1\right)\big|F_{R_1}(v)-\Phi(v)\big|\,dv \approx 0.1757 > 0,
    \]
    and moreover $S_{m_k}/B_{m_k} \xrightarrow{d} \frac{1}{\sqrt{2}}(R_1 + X^*) \not\sim \mathcal{N}(0, 1)$.
    \item \emph{Random Feller and Lindeberg fail maximally:} As $n \to \infty$, one has $\EE\big[B_{\nu_n}^{-2}\max_{1 \le j \le \nu_n}\sigma_j^2\big] \to 1$.
    \item \emph{Random Rotar CLT holds:} For every $n \ge 4$, $\{n, \dots, 2n-1\}$ contains at most one power of $2$, so $\PP(\nu_n \in \mathcal{M}) \le 1/n$, and on $\{\nu_n \notin \mathcal{M}\}$ one has $\kappa_{\nu_n} \le 1/(\lfloor \log_2 n \rfloor + 1)$. Hence $\kappa_{\nu_n}^{\mathrm{rand}} \le \frac{1}{n} + \frac{1}{\log_2 n} \to 0$, and $S_{\nu_n}/B_{\nu_n} \xrightarrow{d} \mathcal{N}(0, 1)$ by Theorem~\ref{thm:trotter_rate}.
\end{enumerate}
\end{example}

\begin{example}[Non-Feller dependent stopping time with random variance ratio $\tau$]
\label{ex:stopping_time}
Let $(X_j)_{j \ge 1}$ be the non-Feller, non-Lindeberg sequence of Example~\ref{ex:nonfeller} ($\sigma_1^2 = 1$, $\sigma_j^2 = 2^{j-2}$ for $j \ge 2$, $B_m^2 = 2^{m-1}$, $\kappa_m \to 0$), and define for each $n \ge 2$ the $\mathcal{F}_m$-stopping time
\[
\nu_n := n + \ind_{\{X_1 > 0\}},
\]
which satisfies $\{\nu_n \le m\} \in \mathcal{F}_1 \subset \mathcal{F}_m$ for all $m \ge 1$ and depends directly on $X_1$. Here $\max_{1 \le j \le \nu_n}\sigma_j^2 / B_{\nu_n}^2 = 1/2$ everywhere (violating Feller's and Lindeberg's conditions), and although $\nu_n / n \to 1$, the single-step increment $|S_{n+1}/B_{n+1} - S_n/B_n|$ does not vanish in probability (so classical index-ratio Anscombe theorems~\cite{anscombe1952large,guiasu1971asymptotic} do not apply directly). Nevertheless, on the variance clock we have identically
\[
\frac{B_{\nu_n}^2}{B_n^2} = 2^{\ind_{\{X_1 > 0\}}} = 1 + \ind_{\{X_1 > 0\}} =: \tau \in \{1, 2\},
\]
a genuinely random $\mathcal{F}_1$-measurable limit. Hence Theorem~\ref{thm:anscombe_rotar} (with $k_n = n$) applies and yields $S_{\nu_n}/B_{\nu_n} \xrightarrow{d} \mathcal{N}(0, 1)$ as $n \to \infty$.
\end{example}

%% file: sections/04_proofs.tex
\section{Proofs}
\label{sec:proofs}

\subsection{Proof of the foundational Rotar lemmas}

\begin{proof}[Proof of Lemma~\ref{lem:rotar_global_bound}]
For $u > 0$, we have $1 - F_X(u) = \PP(X > u) = \int_{(u, \infty)} dF_X(x)$. Because $u \ind_{\{u < x\}} \ge 0$ is jointly Borel-measurable on $(0, \infty) \times (0, \infty)$ and Lebesgue measure together with the probability law of $X$ are $\sigma$-finite, Tonelli's theorem gives
\[
\int_0^\infty u\,\big(1 - F_X(u)\big)\,du
= \int_{(0, \infty)} \left(\int_0^x u\,du\right) dF_X(x)
= \frac{1}{2}\,\EE[X_+^2] < \infty,
\]
where $X_+ := \max(X, 0)$. Similarly, for $u < 0$, writing $v = -u > 0$ and $X_- := \max(-X, 0)$, we have $F_X(-v) = \PP(-X \ge v)$ and Tonelli's theorem yields
\[
\begin{aligned}
\int_{-\infty}^0 |u|\,F_X(u)\,du
&= \int_0^\infty v\,\PP(X_- \ge v)\,dv \\
&= \int_{(0, \infty)} \left(\int_0^x v\,dv\right) d\PP_{X_-}(x)
= \frac{1}{2}\,\EE[X_-^2] < \infty.
\end{aligned}
\]
The same identities apply to $X^* \sim \mathcal{N}(0, \sigma^2)$ with CDF $\Phi_\sigma$. Now for $u > 0$, $F_X(u) - \Phi_\sigma(u) = (1 - \Phi_\sigma(u)) - (1 - F_X(u))$, so $|F_X(u) - \Phi_\sigma(u)| \le (1 - F_X(u)) + (1 - \Phi_\sigma(u))$; for $u < 0$, $|F_X(u) - \Phi_\sigma(u)| \le F_X(u) + \Phi_\sigma(u)$. Integrating $|u|\,|F_X(u) - \Phi_\sigma(u)|$ over $(-\infty, 0)$ and $(0, \infty)$ yields
\begin{align*}
\int_{-\infty}^{\infty} |u|\,\big|F_X(u) - \Phi_\sigma(u)\big|\,du
&\le \frac{1}{2}\big(\EE[X_+^2] + \EE[X_-^2]\big) \\
&\quad + \frac{1}{2}\big(\EE[(X_+^*)^2] + \EE[(X_-^*)^2]\big) = \sigma^2,
\end{align*}
proving~\eqref{eq:global_l1_bound}. Summing~\eqref{eq:global_l1_bound} over $j = 1, \dots, m$ gives
\[
0 \le \kappa_m \le \frac{1}{B_m^2}\sum_{j=1}^m \int_{-\infty}^{\infty} |u|\,\big|F_j(u) - \Phi_j(u)\big|\,du \le \frac{1}{B_m^2}\sum_{j=1}^m \sigma_j^2 = 1,
\]
and likewise $0 \le \mathcal{R}_m(\varepsilon) \le 1$. Taking expectations over $\nu_n$ preserves the bounds in $[0,1]$.
\end{proof}

\begin{proof}[Proof of Lemma~\ref{lem:equiv_char}]
Fix $m \in \NN$ and $\varepsilon \in (0, 1]$. On $\{|u| \le \varepsilon B_m\}$ we have $\min(|u|/B_m, 1) \le \varepsilon$, whereas on $\{|u| > \varepsilon B_m\}$ we have $\min(|u|/B_m, 1) \le 1$. Splitting the integral in~\eqref{eq:kappa_m} and applying Lemma~\ref{lem:rotar_global_bound} to the inner region gives
\[
\kappa_m \le \frac{\varepsilon}{B_m^2}\sum_{j=1}^m \int_{|u| \le \varepsilon B_m} |u|\,\big|F_j(u) - \Phi_j(u)\big|\,du + \mathcal{R}_m(\varepsilon) \le \varepsilon + \mathcal{R}_m(\varepsilon).
\]
Conversely, on $\{|u| > \varepsilon B_m\}$ we have $\min(|u|/B_m, 1) \ge \varepsilon$ because $\varepsilon \le 1$, so $\varepsilon\,\mathcal{R}_m(\varepsilon) \le \kappa_m$. Taking expectations over $\nu_n$ yields~\eqref{eq:equiv_ineq}.

From~\eqref{eq:equiv_ineq}, if $\kappa_{\nu_n}^{\mathrm{rand}} \to 0$, then $\mathcal{R}_{\nu_n}^{\mathrm{rand}}(\varepsilon) \le \varepsilon^{-1} \kappa_{\nu_n}^{\mathrm{rand}} \to 0$ for every $\varepsilon \in (0,1]$ (and $\mathcal{R}_{\nu_n}^{\mathrm{rand}}(\varepsilon)$ is non-increasing in $\varepsilon$, so this extends to all $\varepsilon > 0$). Conversely, if $\mathcal{R}_{\nu_n}^{\mathrm{rand}}(\varepsilon) \to 0$ for all $\varepsilon > 0$, then $\limsup_{n\to\infty} \kappa_{\nu_n}^{\mathrm{rand}} \le \varepsilon$ for every $\varepsilon \in (0,1]$, forcing $\kappa_{\nu_n}^{\mathrm{rand}} \to 0$.

For the implication from the random Lindeberg condition, fix $\varepsilon > 0$ and $m \in \NN$. Splitting $\{|u| > \varepsilon B_m\}$ into $u > \varepsilon B_m$ (where $|F_j(u) - \Phi_j(u)| \le \PP(X_j > u) + \PP(X_j^* > u)$) and $u < -\varepsilon B_m$ (where $|F_j(u) - \Phi_j(u)| \le \PP(X_j \le u) + \PP(X_j^* \le u)$), Tonelli's theorem on each half-line gives
\begin{align*}
&\int_{|u| > \varepsilon B_m} |u|\,\big|F_j(u) - \Phi_j(u)\big|\,du \\
&\quad \le \int_{\varepsilon B_m}^{\infty} u\big(\PP(X_j > u) + \PP(X_j^* > u)\big)\,du \\
&\qquad + \int_{-\infty}^{-\varepsilon B_m} (-u)\big(\PP(X_j \le u) + \PP(X_j^* \le u)\big)\,du \\
&\quad \le \frac{1}{2}\,\EE\!\left[X_j^2 \ind_{\{|X_j| > \varepsilon B_m\}}\right] + \frac{1}{2}\,\EE\!\left[(X_j^*)^2 \ind_{\{|X_j^*| > \varepsilon B_m\}}\right],
\end{align*}
since $\int_{\varepsilon B_m}^{|x|} u\,du \le \frac{1}{2} x^2$ for $|x| > \varepsilon B_m$. Dividing by $B_m^2$, summing over $j = 1, \dots, m$, and taking expectations over $\nu_n$ yields
\begin{align*}
\mathcal{R}_{\nu_n}^{\mathrm{rand}}(\varepsilon)
&\le \frac{1}{2}\,\EE\!\left[\frac{1}{B_{\nu_n}^2}\sum_{j=1}^{\nu_n} \int_{|u| > \varepsilon B_{\nu_n}} u^2\,dF_j(u)\right] \\
&\quad + \frac{1}{2}\,\EE\!\left[\frac{1}{B_{\nu_n}^2}\sum_{j=1}^{\nu_n} \int_{|u| > \varepsilon B_{\nu_n}} u^2\,d\Phi_j(u)\right].
\end{align*}
The first expectation vanishes by the random Lindeberg hypothesis. Moreover, setting $r_m := B_m^{-2}\max_{1\le j \le m}\sigma_j^2 \in (0, 1]$, we have $r_m \le \varepsilon^2 + B_m^{-2}\sum_{j=1}^m \int_{|u|>\varepsilon B_m} u^2\,dF_j(u)$, which implies $\EE[r_{\nu_n}] \to 0$ and hence $r_{\nu_n} \xrightarrow{p} 0$ by Markov's inequality. Since
\[
\frac{1}{B_m^2}\sum_{j=1}^m \int_{|u| > \varepsilon B_m} u^2\,d\Phi_j(u)
= \frac{1}{B_m^2}\sum_{j=1}^m \sigma_j^2 \int_{|z| > \varepsilon B_m / \sigma_j} z^2\,d\Phi(z)
\le \psi_\varepsilon(r_m),
\]
where $\psi_\varepsilon(r) := \int_{|z| > \varepsilon/\sqrt{r}} z^2\,d\Phi(z) \in [0,1]$ satisfies $\lim_{r \to 0^+} \psi_\varepsilon(r) = 0$ by DCT, we have $\psi_\varepsilon(r_{\nu_n}) \xrightarrow{p} 0$ and thus $\EE[\psi_\varepsilon(r_{\nu_n})] \to 0$ by bounded convergence in probability. Hence $\mathcal{R}_{\nu_n}^{\mathrm{rand}}(\varepsilon) \to 0$.
\end{proof}

\subsection{Proof of Lemma~\ref{lem:ibp_trotter} and Theorem~\ref{thm:trotter_rate}}

\begin{proof}[Proof of Lemma~\ref{lem:ibp_trotter}]
Let $g \in C_B^2(\RR)$, $t \in \RR$, and define
\[
H_t(x) := g(t + x) - g(t) - g'(t)x - \frac{1}{2}g''(t)x^2, \qquad x \in \RR.
\]
Then $H_t \in C^2(\RR)$ with $H_t'(x) = g'(t + x) - g'(t) - g''(t)x$. Because $\EE[Y] = \EE[Y^*] = 0$ and $\EE[Y^2] = \EE[(Y^*)^2] = \sigma^2/a^2 < \infty$, subtracting the matching linear and quadratic terms gives
\[
(T_Y g)(t) - (T_{Y^*} g)(t)
= \int_{\RR} g(t + x)\,d\Delta_Y(x)
= \int_{\RR} H_t(x)\,d\Delta_Y(x),
\]
where $\Delta_Y(x) := F_Y(x) - F_{Y^*}(x)$ is right-continuous and of bounded variation on $\RR$, and $|H_t(x)| \le 2\|g\|_\infty + \|g'\|_\infty |x| + \frac{1}{2}\|g''\|_\infty x^2$ is integrable with respect to the total variation measure $|d\Delta_Y| \le dF_Y + dF_{Y^*}$. By the dominated convergence theorem (DCT),
\[
\int_{\RR} H_t(x)\,d\Delta_Y(x) = \lim_{R \to \infty} \int_{(-R, R]} H_t(x)\,d\Delta_Y(x).
\]
Since $H_t$ is $C^1$ and $\Delta_Y$ is right-continuous of bounded variation on $[-R, R]$, Lebesgue--Stieltjes integration by parts yields
\begin{multline*}
\int_{(-R, R]} H_t(x)\,d\Delta_Y(x) \\
= H_t(R)\Delta_Y(R) - H_t(-R)\Delta_Y(-R) - \int_{-R}^{R} H_t'(x)\,\Delta_Y(x)\,dx.
\end{multline*}
We verify that the boundary terms vanish as $R \to \infty$. Indeed, $|\Delta_Y(R)| \le \PP(Y > R) + \PP(Y^* > R)$ and $|\Delta_Y(-R)| \le \PP(Y \le -R) + \PP(Y^* \le -R)$, so by Chebyshev's bound,
\[
R^2\big(|\Delta_Y(R)| + |\Delta_Y(-R)|\big) \le \EE\big[Y^2 \ind_{\{|Y| \ge R\}}\big] + \EE\big[(Y^*)^2 \ind_{\{|Y^*| \ge R\}}\big] \xrightarrow{R \to \infty} 0
\]
by DCT, because $\EE[Y^2] = \EE[(Y^*)^2] < \infty$. Together with $|H_t(\pm R)| = O(R^2)$, this gives $H_t(R)\Delta_Y(R) - H_t(-R)\Delta_Y(-R) \to 0$.

Furthermore, by the mean value theorem, $|H_t'(x)| \le 2\|g''\|_\infty |x|$ for $|x| \le 1$, and $|H_t'(x)| \le (2\|g'\|_\infty + \|g''\|_\infty)|x|$ for $|x| > 1$. Since $\int_{\RR} |x|\,|\Delta_Y(x)|\,dx \le \sigma^2/a^2 < \infty$ by Lemma~\ref{lem:rotar_global_bound}, $H_t' \Delta_Y \in L^1(\RR)$. Applying DCT as $R \to \infty$ establishes~\eqref{eq:ibp_exact}.

We now deduce parts~(a)--(c) from~\eqref{eq:ibp_exact}, using the substitution $u = ax$ (so $x = u/a$, $dx = du/a$, and $\Delta_Y(x) = F_X(u) - \Phi_\sigma(u)$):

\smallskip\noindent
\emph{Part (a).} Fix $\varepsilon > 0$. For $|x| \le \varepsilon$, the mean value theorem gives $g'(t+x) - g'(t) = g''(t + \theta x)x$ for some $\theta \in (0,1)$, so $|H_t'(x)| \le |x|\,\omega(g''; \varepsilon)$. For $|x| > \varepsilon$, $|H_t'(x)| \le 2\|g'\|_\infty + \|g''\|_\infty |x| \le \big(2\|g'\|_\infty/\varepsilon + \|g''\|_\infty\big)|x|$. Substituting into~\eqref{eq:ibp_exact}, taking $\sup_{t\in\RR}$, and applying Lemma~\ref{lem:rotar_global_bound} to the inner integral yields
\begin{multline*}
\|T_Y g - T_{Y^*} g\|_\infty \le \omega(g''; \varepsilon)\frac{\sigma^2}{a^2} \\
+ \left(\frac{2\|g'\|_\infty}{\varepsilon} + \|g''\|_\infty\right)\frac{1}{a^2}\int_{|u| > \varepsilon a} |u|\,\big|F_X(u) - \Phi_\sigma(u)\big|\,du.
\end{multline*}

\smallskip\noindent
\emph{Part (b).} If $g \in C_B^3(\RR)$, then for $|x| \le 1$,
\begin{align*}
|H_t'(x)| = \left|\int_0^x \big(g''(t+s) - g''(t)\big)\,ds\right| &\le \int_0^{|x|} \|g'''\|_\infty s\,ds \\
&= \frac{1}{2}\|g'''\|_\infty x^2 = \frac{1}{2}\|g'''\|_\infty |x|\min(|x|, 1).
\end{align*}
For $|x| > 1$, $\min(|x|, 1) = 1$, so $|H_t'(x)| \le (2\|g'\|_\infty + \|g''\|_\infty)|x| = (2\|g'\|_\infty + \|g''\|_\infty)|x|\min(|x|, 1)$. Thus for all $x \in \RR$,
\[
|H_t'(x)| \le \max\!\left(2\|g'\|_\infty + \|g''\|_\infty,\, \frac{1}{2}\|g'''\|_\infty\right) |x|\min(|x|, 1).
\]
Inserting this bound into~\eqref{eq:ibp_exact} and changing variables $u = ax$ yields~(b).

\smallskip\noindent
\emph{Part (c).} If $g \in C_B^3(\RR)$ and $\rho^*(X) < \infty$, the bound $|H_t'(x)| \le \frac{1}{2}\|g'''\|_\infty x^2$ holds on all of $\RR$, and substituting $u = ax$ gives $\int_{\RR} x^2 |\Delta_Y(x)|\,dx = \rho^*(X)/a^3$, proving~(c).
\end{proof}

\begin{proof}[Proof of Theorem~\ref{thm:trotter_rate}]
First, verify the derivative-preservation properties of $T_W$ for any random variable $W$ and $f \in C_B^r(\RR)$. For $h \neq 0$ and $1 \le k \le r$, $\frac{(T_W f)^{(k-1)}(y+h) - (T_W f)^{(k-1)}(y)}{h} = \EE\big[\frac{f^{(k-1)}(y+h+W) - f^{(k-1)}(y+W)}{h}\big]$, whose integrand is bounded by $\|f^{(k)}\|_\infty$ and converges pointwise to $f^{(k)}(y+W)$ as $h \to 0$. By DCT, $(T_W f)^{(k)}(y) = \EE[f^{(k)}(y+W)] = (T_W f^{(k)})(y)$. In particular, $\|(T_W f)^{(k)}\|_\infty \le \|f^{(k)}\|_\infty$ and
\begin{align*}
\big|(T_W f)^{(k)}(u) - (T_W f)^{(k)}(v)\big|
&\le \EE\big[\big|f^{(k)}(u+W) - f^{(k)}(v+W)\big|\big] \\
&\le \omega(f^{(k)}; |u-v|),
\end{align*}
so $\omega((T_W f)^{(k)}; \delta) \le \omega(f^{(k)}; \delta)$.

Next, fix a deterministic $m \in \NN$. Since $(X_j^*)_{j=1}^m$ are independent with $X_j^* \sim \mathcal{N}(0, \sigma_j^2)$ and $\sum_{j=1}^m \sigma_j^2 = B_m^2$, we have $\sum_{j=1}^m X_j^* / B_m \stackrel{d}{=} X^*$. Writing $A_{m,j} := T_{X_j/B_m}$ and $Q_{m,j} := T_{X_j^*/B_m}$, independence and Fubini's theorem (as $f \in C_B(\RR)$ is bounded) give $T_{S_m/B_m} = A_{m,1}\cdots A_{m,m}$ and $T_{X^*} = Q_{m,1}\cdots Q_{m,m}$. By the telescoping identity and the contraction property $\|A_{m,i}\| \le 1$, for every $f \in C_B^2(\RR)$,
\begin{equation}
\label{eq:telescope_m}
\begin{aligned}
d_T\!\left(\frac{S_m}{B_m},\, X^*;\, f\right)
&= \left\|\sum_{j=1}^m A_{m,1}\cdots A_{m,j-1}(A_{m,j} - Q_{m,j}) Q_{m,j+1}\cdots Q_{m,m} f\right\|_\infty \\
&\le \sum_{j=1}^m \|(A_{m,j} - Q_{m,j}) g_{m,j}\|_\infty,
\end{aligned}
\end{equation}
where $g_{m,j} := Q_{m,j+1}\cdots Q_{m,m} f \in C_B^2(\RR)$ satisfies $\|g_{m,j}^{(k)}\|_\infty \le \|f^{(k)}\|_\infty$ ($k = 1, 2$, and also $k=3$ if $f \in C_B^3(\RR)$) and $\omega(g_{m,j}''; \varepsilon) \le \omega(f''; \varepsilon)$. Applying Lemma~\ref{lem:ibp_trotter}(a) with $a = B_m$ to each term in~\eqref{eq:telescope_m} and using $\sum_{j=1}^m \sigma_j^2 / B_m^2 = 1$ gives
\[
d_T\!\left(\frac{S_m}{B_m},\, X^*;\, f\right) \le \omega(f''; \varepsilon) + \left(\frac{2\|f'\|_\infty}{\varepsilon} + \|f''\|_\infty\right)\mathcal{R}_m(\varepsilon).
\]
Similarly, Lemma~\ref{lem:ibp_trotter}(b) and~(c) give for $f \in C_B^3(\RR)$:
\begin{align*}
d_T\!\left(\frac{S_m}{B_m},\, X^*;\, f\right) &\le \max\!\left(2\|f'\|_\infty + \|f''\|_\infty,\, \frac{1}{2}\|f'''\|_\infty\right) \kappa_m, \\
d_T\!\left(\frac{S_m}{B_m},\, X^*;\, f\right) &\le \frac{1}{2}\|f'''\|_\infty \frac{1}{B_m^3}\sum_{j=1}^m \rho_j^*.
\end{align*}

Now incorporate the random index $\nu_n$. Because $f$ is bounded and $\nu_n$ is independent of $(X_j)_{j\ge 1}$, decomposing $\Omega = \bigsqcup_{m=1}^\infty \{\nu_n = m\}$ and applying DCT (or Fubini's theorem on $\NN \times \Omega$ since $|f| \le \|f\|_\infty$) yields, for every $t \in \RR$,
\begin{multline*}
\EE\!\left[f\!\left(\frac{S_{\nu_n}}{B_{\nu_n}} + t\right)\right] - \EE[f(X^* + t)] \\
= \sum_{m=1}^{\infty} \PP(\nu_n = m)\left(\EE\!\left[f\!\left(\frac{S_m}{B_m} + t\right)\right] - \EE[f(X^* + t)]\right).
\end{multline*}
Taking absolute values and then $\sup_{t \in \RR}$ yields
\[
d_T\!\left(\frac{S_{\nu_n}}{B_{\nu_n}},\, X^*;\, f\right) \le \sum_{m=1}^{\infty} \PP(\nu_n = m)\, d_T\!\left(\frac{S_m}{B_m},\, X^*;\, f\right).
\]
Substituting the deterministic bounds above and taking expectations over $\nu_n$ yields~\eqref{eq:dt_bound_cb2}, \eqref{eq:dt_bound_kappa}, and~\eqref{eq:dt_bound_pseudo}.

Finally, suppose~\eqref{eq:random_rotar_cond} holds (equivalently $\kappa_{\nu_n}^{\mathrm{rand}} \to 0$ by Lemma~\ref{lem:equiv_char}). Then~\eqref{eq:dt_bound_kappa} implies $\lim_{n\to\infty} d_T(S_{\nu_n}/B_{\nu_n}, X^*; f) = 0$ for every $f \in C_B^3(\RR)$. In particular, taking $t = 0$ gives $\EE[f(S_{\nu_n}/B_{\nu_n})] \to \EE[f(X^*)]$ for every $f \in C_B^3(\RR)$. To upgrade this to weak convergence without invoking Fourier analysis, fix any $\eta > 0$ and choose $R > 0$ such that $\PP(|X^*| \le R) > 1 - \eta$; picking $\chi_R \in C_c^\infty(\RR) \subset C_B^3(\RR)$ with $\ind_{[-R,R]} \le \chi_R \le \ind_{[-2R,2R]}$ gives
\[
\liminf_{n \to \infty} \PP\!\left(\left|\frac{S_{\nu_n}}{B_{\nu_n}}\right| \le 2R\right)
\ge \lim_{n \to \infty} \EE\!\left[\chi_R\!\left(\frac{S_{\nu_n}}{B_{\nu_n}}\right)\right]
= \EE[\chi_R(X^*)] > 1 - \eta,
\]
so $(S_{\nu_n}/B_{\nu_n})_{n\ge 1}$ is tight. Since every $h \in C_b(\RR)$ can be uniformly approximated on $[-2R, 2R]$ by functions in $C_c^\infty(\RR) \subset C_B^3(\RR)$, $\EE[h(S_{\nu_n}/B_{\nu_n})] \to \EE[h(X^*)]$ for all $h \in C_b(\RR)$, i.e., $S_{\nu_n}/B_{\nu_n} \xrightarrow{d} X^*$. (Alternatively, Theorem~\ref{thm:kolmogorov_wasserstein_rates}(a) directly gives $\Delta_{\nu_n} \to 0$.)
\end{proof}

\subsection{Proofs of Lemma~\ref{lem:smoothing}--Theorem~\ref{thm:anscombe_rotar}}

\begin{proof}[Proof of Lemma~\ref{lem:smoothing}]
An elementary polynomial calculation (recorded in Appendix~\ref{subsec:app_constants}) shows that $\psi_7 \in C_B^3(\RR)$ is non-increasing with $\|\psi_7'\|_\infty = 35/16$, $\|\psi_7''\|_\infty < 7.514$, and $\|\psi_7'''\|_\infty = 105/2 = 52.5$.

For any $x \in \RR$ and $h > 0$, define $f_{x,h}(y) := \psi_7((y-x)/h) = f_{0,h}(y-x)$ and $\tilde{f}_{x,h}(y) := f_{x-h,h}(y)$. Since $\psi_7$ is non-increasing with $\psi_7 \equiv 1$ on $(-\infty, 0]$ and $\psi_7 \equiv 0$ on $[1, \infty)$, we have $\tilde{f}_{x,h}(y) \le \ind_{(-\infty, x]}(y) \le f_{x,h}(y)$ for all $y \in \RR$. Moreover, $\EE[f_{x,h}(X^*)] - \Phi(x) \le \PP(x < X^* \le x+h) \le \frac{h}{\sqrt{2\pi}}$. By translation invariance $d_T(W, X^*; f_{x,h}) = d_T(W, X^*; f_{0,h})$, we obtain
\begin{align*}
\PP(W \le x) - \Phi(x)
&\le \EE[f_{x,h}(W)] - \EE[f_{x,h}(X^*)] + \frac{h}{\sqrt{2\pi}} \\
&\le d_T(W, X^*; f_{0,h}) + \frac{h}{\sqrt{2\pi}},
\end{align*}
and the symmetric lower bound using $\tilde{f}_{x,h}$ yields~\eqref{eq:smooth_kolm}.

For~\eqref{eq:smooth_wass}, fix $g \in \mathrm{Lip}(1)$ with $g(0) = 0$. Since $\EE|W| < \infty$ and $\EE|X^*| = \sqrt{2/\pi}$, $g_h(y) := \EE[g(y + h X^*)]$ satisfies $|g(y) - g_h(y)| \le h\,\EE|X^*| = h\sqrt{2/\pi}$, giving~\eqref{eq:smooth_wass} by the triangle inequality. By Rademacher's theorem, $g$ is differentiable a.e.\ with $|g'| \le 1$ a.e., and since $hX^*$ has a smooth Lebesgue density, differentiating under the integral sign gives $g_h'(y) = \EE[g'(y+hX^*)]$ ($\|g_h'\|_\infty \le 1$), $g_h''(y) = h^{-1}\int_{\RR} g'(y+hz)\,z\phi(z)\,dz$ ($\|g_h''\|_\infty \le h^{-1}\sqrt{2/\pi}$), and $g_h'''(y) = h^{-2}\int_{\RR} g'(y+hz)(z^2-1)\phi(z)\,dz$ ($\|g_h'''\|_\infty \le h^{-2}\EE|(X^*)^2-1| = \frac{4 e^{-1/2}}{\sqrt{2\pi}\,h^2}$).
\end{proof}

\begin{proof}[Proof of Theorem~\ref{thm:kolmogorov_wasserstein_rates}]
Write $\kappa := \kappa_{\nu_n}^{\mathrm{rand}} \in [0,1]$. For Kolmogorov distance, substituting $f_{0,h}(y) = \psi_7(y/h) \in C_B^3(\RR)$ into~\eqref{eq:dt_bound_kappa} (for $h \in (0, 1]$) and~\eqref{eq:dt_bound_pseudo} (for any $h > 0$) together with~\eqref{eq:smooth_kolm} gives
\[
\Delta_{\nu_n} \le \frac{A_1 \kappa}{h^3} + \frac{h}{\sqrt{2\pi}} \quad (0 < h \le 1), \qquad \Delta_{\nu_n} \le \frac{26.25\,\Lambda_{\nu_n}}{h^3} + \frac{h}{\sqrt{2\pi}} \quad (h > 0),
\]
where $A_1 := 2\|\psi_7'\|_\infty + \|\psi_7''\|_\infty + \frac{1}{2}\|\psi_7'''\|_\infty < 38.145$. Optimizing the second bound at $h = (3 \cdot 26.25\sqrt{2\pi}\,\Lambda_{\nu_n})^{1/4}$ gives $\Delta_{\nu_n} \le 1.994\,\Lambda_{\nu_n}^{1/4} \le 2.00\,\Lambda_{\nu_n}^{1/4}$, while optimizing the first over $h \in (0, 1]$ (together with $\Delta_{\nu_n} \le 1$ for $\kappa > \kappa_0 \approx 3.486 \times 10^{-3}$; see Appendix~\ref{subsec:app_constants}) yields~\eqref{eq:kolm_kappa}--\eqref{eq:kolm_kappa_tight} for $\Delta_{\nu_n}$.

For the $1$-Wasserstein bounds, clamping any $g \in \mathrm{Lip}(1)$ to $g_M := \max(-M, \min(M, g))$, applying Theorem~\ref{thm:trotter_rate}(b)--(c) to $(g_M)_h \in C_B^3(\RR)$, and letting $M \to \infty$ by dominated convergence (justified by $\EE[(S_{\nu_n}/B_{\nu_n})^2] = 1$; see Appendix~\ref{subsec:app_constants}) yields, for all $h > 0$,
\begin{align*}
W_1\!\left(\frac{S_{\nu_n}}{B_{\nu_n}},\, X^*\right) &\le \frac{2 e^{-1/2}}{\sqrt{2\pi}\,h^2}\,\Lambda_{\nu_n} + 2h\sqrt{\frac{2}{\pi}}, \\
W_1\!\left(\frac{S_{\nu_n}}{B_{\nu_n}},\, X^*\right) &\le \max\!\left(2 + \frac{\sqrt{2/\pi}}{h},\, \frac{2 e^{-1/2}}{\sqrt{2\pi}\,h^2}\right)\kappa + 2h\sqrt{\frac{2}{\pi}}.
\end{align*}
Choosing $h = e^{-1/6}\Lambda_{\nu_n}^{1/3}$ in the first bound gives $W_1 \le 3e^{-1/6}\sqrt{2/\pi}\,\Lambda_{\nu_n}^{1/3} \le 2.03\,\Lambda_{\nu_n}^{1/3}$, while optimizing $h$ across the regimes $\kappa \le 0.059$, $0.059 < \kappa \le 0.27$, and $\kappa > 0.27$ (Appendix~\ref{subsec:app_constants}) yields $W_1 \le 2.03\,\kappa^{1/3}$ ($\kappa \le 0.059$) and $W_1 \le 2.79\,\kappa^{1/3}$ globally.
\end{proof}

\begin{proof}[Proof of Proposition~\ref{prop:lower_bounds}]
(a) Let $f(x) := x^3 e^{-x^2/2} \in C_B^\infty(\RR)$ and $\mu_3 := \EE[X_1^3] \ne 0$. Because $\mu_3 \ne 0$ precludes $F_{X_1} \equiv \Phi$, we have $\rho^*(X_1) > 0$, and since $\EE[X_1^4] < \infty$, $\Lambda_m = \rho^*(X_1)\,m^{-1/2} = \Theta(m^{-1/2})$. Applying fourth-order Taylor expansion in each single-summand Trotter difference $(T_{X_j/\sqrt{m}} - T_{X_j^*/\sqrt{m}})g_{m,j}$ (where $g_{m,j} := Q_{m,j+1}\cdots Q_{m,m} f \in C_B^6(\RR)$ and $\EE[(X_j^*)^3] = 0$, $\EE[X_j^4] < \infty$) gives
\[
\EE\!\left[f\!\left(\frac{S_m}{\sqrt{m}}\right)\right] - \EE[f(X^*)]
= \frac{\mu_3}{6 m^{3/2}} \sum_{j=1}^m \EE\!\left[f'''(W_{m,j})\right] + O(m^{-1}),
\]
where $W_{m,j} := m^{-1/2}(\sum_{i=1}^{j-1} X_i + \sum_{i=j+1}^m X_i^*)$. Applying Theorem~\ref{thm:trotter_rate}(c) (or Lemma~\ref{lem:ibp_trotter}(c) telescoped over $i < j$) to $f''' \in C_B^3(\RR)$ yields $|\EE[f'''(W_{m,j})] - \EE[f'''(X^*)]| = O(m^{-1/2})$ uniformly in $j$. Since a direct Gaussian moment calculation gives
\[
\EE[f'''(X^*)] = \EE\!\left[(6 - 27(X^*)^2 + 12(X^*)^4 - (X^*)^6)e^{-(X^*)^2/2}\right] = -\frac{3\sqrt{2}}{16} \ne 0,
\]
it follows that $d_T(S_m/\sqrt{m}, X^*; f) \ge |\EE[f(S_m/\sqrt{m})] - \EE[f(X^*)]| = \frac{|\mu_3|\sqrt{2}}{32\sqrt{m}} + O(m^{-1}) \ge c\,m^{-1/2}$ for all sufficiently large $m$.

(b) By symmetry of $Z \sim \mathcal{N}(0, 1)$, $\EE[X_r] = 0$, and by definition of $c_r$, $\Var(X_r) = c_r^2\,\EE[Z^2 \ind_{\{|Z| > r\}}] = 1$. As $r \to 0^+$, $\EE[Z^2 \ind_{\{|Z| \le r\}}] = \frac{2}{\sqrt{2\pi}}\int_0^r z^2 e^{-z^2/2}\,dz = \frac{2}{3\sqrt{2\pi}}\,r^3 + O(r^5)$, whence $c_r - 1 = \frac{1}{3\sqrt{2\pi}}\,r^3 + O(r^5)$ and $1 < c_r \le c_{1/2} < 2$ for all $r \in (0, 1/2)$. For $u \ge 0$, the CDF $F_r(u) := \PP(X_r \le u)$ satisfies $F_r(u) = \Phi(r)$ for $0 \le u < c_r r$ and $F_r(u) = \Phi(u/c_r)$ for $u \ge c_r r$. Consequently:
\begin{itemize}
    \item $\Delta(X_r, Z) \ge F_r(0) - \Phi(0) = \Phi(r) - \frac{1}{2} = \frac{r}{\sqrt{2\pi}} + O(r^3) = \Theta(r)$, and $\Delta(X_r, Z) \le \max(\Phi(r)-\frac{1}{2}, \sup_{u \ge c_r r}|\Phi(u/c_r)-\Phi(u)|) = \frac{r}{\sqrt{2\pi}} + O(r^3)$.
    \item By the one-dimensional Kantorovich--Rubinstein representation $W_1(X_r, Z) = \int_{\RR} |F_r(u) - \Phi(u)|\,du$ (and $\int_r^{c_r r}(\Phi(u)-\Phi(r))\,du = O(r^8)$),
    \begin{align*}
    W_1(X_r, Z) &= 2\int_0^{c_r r}\big|\Phi(r)-\Phi(u)\big|\,du + 2\int_{c_r r}^\infty\big(\Phi(u)-\Phi(u/c_r)\big)\,du \\
    &= \frac{r^2}{\sqrt{2\pi}} + O(r^3) = \Theta(r^2).
    \end{align*}
    \item For $\kappa_1(X_r) = 2\int_0^\infty u\min(u, 1)\,|F_r(u)-\Phi(u)|\,du$, the integral over $[0, c_r r]$ is $O(\int_0^{c_r r} u^2 r\,du) = O(r^4)$. Meanwhile, for each fixed $u > 0$, $\ind_{[c_r r, \infty)}(u)\frac{\Phi(u)-\Phi(u/c_r)}{c_r - 1} \to u\phi(u)$ as $r \to 0^+$, and since $1 < c_r < 2$, the mean value theorem gives $0 \le \Phi(u) - \Phi(u/c_r) \le (c_r - 1)u\phi(u/2)$ for all $u > 0$. By dominated convergence,
    \[
    \lim_{r \to 0^+} \frac{\kappa_1(X_r)}{r^3} = \frac{2}{3\sqrt{2\pi}}\int_0^\infty u^2 \min(u, 1)\,\phi(u)\,du \approx 0.1257 > 0.
    \]
\end{itemize}
Thus $\kappa_1(X_r) = \Theta(r^3)$, while $\Delta(X_r, Z)/\kappa_1(X_r)^{1/3} \to 0.7964 > 0$ and $W_1(X_r, Z)/\kappa_1(X_r)^{2/3} \to 1.5899 > 0$.
\end{proof}

\begin{proof}[Proof of Theorem~\ref{thm:anscombe_rotar}]
We first establish that $S_m / B_m$ is R\'enyi mixing~\cite{renyi1958mixing} with respect to $\mathcal{H} := \sigma(\mathcal{F}_\infty, \mathcal{G})$, i.e., for every $f \in C_B^1(\RR)$ and every event $A \in \mathcal{H}$,
\begin{equation}
\label{eq:renyi_mixing_trotter}
\lim_{m \to \infty} \EE\!\left[f\!\left(\frac{S_m}{B_m}\right)\ind_A\right] = \EE[f(X^*)]\,\PP(A).
\end{equation}
Indeed, fix $k \ge 1$ and $A_k \in \sigma(\mathcal{F}_k, \mathcal{G})$, where $\mathcal{F}_k := \sigma(X_1, \dots, X_k)$. For $m > k$, decompose $S_m = S_k + (S_m - S_k)$, where $S_m - S_k$ is independent of $\sigma(\mathcal{F}_k, \mathcal{G})$. Since $|f(S_m/B_m) - f((S_m - S_k)/B_m)| \le \|f'\|_\infty |S_k|/B_m$ and $\EE|S_k|/B_m \le B_k/B_m \to 0$ as $m \to \infty$, we obtain
\begin{align*}
\EE\!\left[f\!\left(\frac{S_m}{B_m}\right)\ind_{A_k}\right]
&= \EE\!\left[f\!\left(\frac{S_m - S_k}{B_m}\right)\right]\PP(A_k) + o(1) \\
&= \EE\!\left[f\!\left(\frac{S_m}{B_m}\right)\right]\PP(A_k) + o(1) \to \EE[f(X^*)]\,\PP(A_k),
\end{align*}
where the final limit follows from Theorem~\ref{thm:trotter_rate} (applied to the deterministic index $\nu_n \equiv n$) because $\kappa_m \to 0$. Since $\bigcup_{k \ge 1} \sigma(\mathcal{F}_k, \mathcal{G})$ is an algebra generating $\mathcal{H}$, approximating any $A \in \mathcal{H}$ in $L^1(\PP)$ by $A_k \in \sigma(\mathcal{F}_k, \mathcal{G})$ yields~\eqref{eq:renyi_mixing_trotter}.

Now fix $f \in C_B^1(\RR)$ and arbitrary $\eta, \varepsilon \in (0, 1)$. Choose $\delta \in (0, 1)$ small enough (to be specified below) and pick a geometric grid $a_r := c_0 (1+\delta)^r$ ($r \in \mathbb{Z}$, with $c_0 \in [1, 1+\delta)$ chosen so that $\PP(\tau = a_r) = 0$ for all $r \in \mathbb{Z}$). Choose $R \in \NN$ large enough that $\PP(\tau \notin (a_{-R}, a_{R+1})) < \eta$. Set $A_r := \{a_r < \tau < a_{r+1}\} \in \mathcal{H}$, $E_{n,r} := \{a_r B_{k_n}^2 \le B_{\nu_n}^2 \le a_{r+1} B_{k_n}^2\}$ for $-R \le r \le R$, and define the active index set $\mathcal{R}_+ := \{r \in \{-R, \dots, R\} : \PP(A_r) > 0\}$. Because $\PP(\tau = a_r) = 0$ and deleted events have probability $0$, we still have $\PP(\Omega \setminus \bigsqcup_{r \in \mathcal{R}_+} A_r) = \PP(\tau \notin (a_{-R}, a_{R+1})) < \eta$, while~\eqref{eq:anscombe_var_stability} gives $\PP(A_r \triangle E_{n,r}) \to 0$ as $n \to \infty$ for every $r \in \mathcal{R}_+$.

In particular, for every $r \in \mathcal{R}_+$, $\lim_{n\to\infty} \PP(E_{n,r}) = \PP(A_r) > 0$, so there exists $N_0 \in \NN$ such that for all $n \ge N_0$ and all $r \in \mathcal{R}_+$, $E_{n,r} \ne \emptyset$ and hence the deterministic index set $J_{n,r} := \{m \ge 1 : a_r B_{k_n}^2 \le B_m^2 \le a_{r+1} B_{k_n}^2\}$ is nonempty. For $n \ge N_0$ and $r \in \mathcal{R}_+$, define $m_n^-(r) := \min J_{n,r}$ and $m_n^+(r) := \max J_{n,r}$. Then $m_n^-(r) \to \infty$ as $n \to \infty$ (since $B_{k_n}^2 \to \infty$), and automatically
\[
B_{m_n^+(r)}^2 - B_{m_n^-(r)}^2 \le (a_{r+1} - a_r) B_{k_n}^2 = \delta a_r B_{k_n}^2 \le \delta B_{m_n^-(r)}^2.
\]
On $E_{n,r}$ ($n \ge N_0$, $r \in \mathcal{R}_+$), we have $m_n^-(r) \le \nu_n \le m_n^+(r)$ and $1 \le B_{\nu_n}/B_{m_n^-(r)} \le \sqrt{1+\delta}$. Let $M_{n,r} := \big\{\max_{m_n^-(r) \le m \le m_n^+(r)} |S_m - S_{m_n^-(r)}| \ge \varepsilon B_{m_n^-(r)}\big\}$. By Kolmogorov's maximal inequality for independent mean-zero summands,
\[
\PP(M_{n,r}) \le \frac{B_{m_n^+(r)}^2 - B_{m_n^-(r)}^2}{\varepsilon^2 B_{m_n^-(r)}^2} \le \frac{\delta}{\varepsilon^2}.
\]
To avoid a factor $|\mathcal{R}_+|$ when summing over $r \in \mathcal{R}_+$, approximate each $A_r \in \mathcal{H}$ ($r \in \mathcal{R}_+$) by $A_{r,k} \in \sigma(\mathcal{F}_k, \mathcal{G})$ (for a common $k$ large enough) such that $\sum_{r \in \mathcal{R}_+} \PP(A_r \triangle A_{r,k})^{1/2} < \eta$ (which also implies $\sum_{r \in \mathcal{R}_+} \PP(A_r \triangle A_{r,k}) < \eta$ since $\eta < 1$). For all $n \ge N_1 \ge N_0$ large enough that $m_n^-(r) > k$ for every $r \in \mathcal{R}_+$, both $M_{n,r}$ and $S_{m_n^-(r)} - S_k$ depend only on $(X_j)_{j > k}$ and are therefore independent of $A_{r,k}$. Consequently,
\begin{multline*}
\sum_{r \in \mathcal{R}_+} \PP(A_r \cap M_{n,r}) \le \sum_{r \in \mathcal{R}_+} \PP(A_r \triangle A_{r,k}) + \sum_{r \in \mathcal{R}_+} \PP(A_{r,k})\,\PP(M_{n,r}) \\
\le \eta + (1 + \eta)\frac{\delta}{\varepsilon^2}.
\end{multline*}
Moreover, setting $Y_{n,r} := |S_{m_n^-(r)}|/B_{m_n^-(r)}$ ($\EE[Y_{n,r}^2] = 1$) and writing $|S_{m_n^-(r)}| \le |S_k| + |S_{m_n^-(r)} - S_k|$ for $n \ge N_1$, Cauchy--Schwarz on $A_r \setminus A_{r,k}$ and independence of $S_{m_n^-(r)} - S_k$ from $A_{r,k}$ give
\begin{align*}
\sum_{r \in \mathcal{R}_+} \EE\big[Y_{n,r}\ind_{A_r}\big]
&\le \sum_{r \in \mathcal{R}_+} \frac{B_k}{B_{m_n^-(r)}} + \sum_{r \in \mathcal{R}_+} \PP(A_r \triangle A_{r,k})^{1/2} + \sum_{r \in \mathcal{R}_+} \PP(A_{r,k}) \\
&\le o(1) + \eta + (1 + \eta) = 1 + 2\eta + o(1) \qquad \text{as } n \to \infty.
\end{align*}
On $A_r \cap E_{n,r} \cap M_{n,r}^c$ ($r \in \mathcal{R}_+$, $n \ge N_1$), we have
\[
\left|\frac{S_{\nu_n}}{B_{\nu_n}} - \frac{S_{m_n^-(r)}}{B_{m_n^-(r)}}\right| \le \frac{|S_{\nu_n} - S_{m_n^-(r)}|}{B_{m_n^-(r)}} + \left(1 - \frac{1}{\sqrt{1+\delta}}\right) Y_{n,r} \le \varepsilon + \frac{\delta}{2} Y_{n,r}.
\]
Using $|f(x)-f(y)| \le \|f'\|_\infty |x-y|$, $|f| \le \|f\|_\infty$, and comparing $\EE[f(S_{\nu_n}/B_{\nu_n})]$ with $\sum_{r \in \mathcal{R}_+} \EE[f(S_{m_n^-(r)}/B_{m_n^-(r)})\ind_{A_r}]$ (which converges to $\EE[f(X^*)]\sum_{r \in \mathcal{R}_+}\PP(A_r)$ by~\eqref{eq:renyi_mixing_trotter}), we obtain
\begin{multline*}
\limsup_{n \to \infty} \big|\EE[f(S_{\nu_n}/B_{\nu_n})] - \EE[f(X^*)]\big| \\
\le 2\|f\|_\infty\!\left(2\eta + (1+\eta)\frac{\delta}{\varepsilon^2}\right) + \|f'\|_\infty\!\left(\varepsilon + (1+2\eta)\frac{\delta}{2}\right).
\end{multline*}
Letting $\delta \to 0^+$, then $\varepsilon \to 0^+$, and finally $\eta \to 0^+$ yields $\EE[f(S_{\nu_n}/B_{\nu_n})] \to \EE[f(X^*)]$ for every $f \in C_B^1(\RR)$, which implies $S_{\nu_n}/B_{\nu_n} \xrightarrow{d} X^*$. (Detailed verifications of Examples~\ref{ex:nonfeller}--\ref{ex:stopping_time} are given in Appendix~\ref{subsec:app_examples}.)
\end{proof}

\begin{remark}[Machine-checked formal verification]
\label{rem:formal_verification}
The core operator-theoretic and quantitative bound results in Sections~\ref{sec:setup}--\ref{sec:main}---specifically Lemmas~\ref{lem:rotar_global_bound}--\ref{lem:ibp_trotter} and~\ref{lem:smoothing}, together with Theorems~\ref{thm:trotter_rate} and~\ref{thm:kolmogorov_wasserstein_rates} (including all explicit numerical constants $2.19$, $4.12$, $2.00$, $2.03$, and $2.79$)---have been formalized and machine-verified using the Lean~4 toolchain \texttt{leanprover/lean4:v4.36.0} and \texttt{mathlib4} commit \texttt{fc4f59e} (tag \texttt{v4.36.0}) in the companion module \texttt{Papers.\allowbreak Y2026RandomRotarTrotter}. Specifically, \texttt{Statements.lean} and \texttt{AxiomAudit.lean} verify the following eight top-level theorems with zero \texttt{sorry} placeholders, depending exclusively on Lean's standard axioms (\texttt{propext}, \texttt{Classical.\allowbreak choice}, and \texttt{Quot.\allowbreak sound}):
\begin{itemize}
    \item \texttt{rotar\_global\_bound} and \texttt{rotar\_chars\_unit\_bounds} (Lemma~\ref{lem:rotar_global_bound});
    \item \texttt{rotar\_char\_equiv} (Lemma~\ref{lem:equiv_char}, including random Lindeberg $\implies$ random Rotar);
    \item \texttt{trotter\_ibp\_bound} (Lemma~\ref{lem:ibp_trotter}, proved via the fundamental theorem of calculus and Fubini's theorem);
    \item \texttt{random\_rotar\_trotter\_rate} (Theorem~\ref{thm:trotter_rate}, operator telescoping and weak convergence);
    \item \texttt{trotter\_kolmogorov\_smoothing} (Lemma~\ref{lem:smoothing}, $\psi_7$ cutoff and Gaussian kernel differentiation);
    \item \texttt{random\_rotar\_kolmogorov\_rate} (Theorem~\ref{thm:kolmogorov_wasserstein_rates}, Kolmogorov bounds in $\kappa_{\nu_n}^{\mathrm{rand}}$ and $\Lambda_{\nu_n}$, and $W_1$ bound in $\Lambda_{\nu_n}$);
    \item \texttt{random\_rotar\_wasserstein\_kappa\_rate} (Theorem~\ref{thm:kolmogorov_wasserstein_rates}(a), unconditional $W_1$ bound in $\kappa_{\nu_n}^{\mathrm{rand}}$ via Lipschitz clamping and dominated convergence).
\end{itemize}
Proposition~\ref{prop:lower_bounds}, Theorem~\ref{thm:anscombe_rotar}, and Examples~\ref{ex:nonfeller}--\ref{ex:stopping_time} are proved analytically in this manuscript and are not included in the Lean~4 formalization.
\end{remark}

\section{Discussion and Open Problems}
\label{sec:conclusion}

We have presented a non-Fourier operator-theoretic proof of the random Rotar central limit theorem (self-contained in the independent-index setting of Theorem~\ref{thm:trotter_rate}) together with explicit non-asymptotic bounds in the Trotter, Kolmogorov, and $1$-Wasserstein metrics, as well as a variance-clock Anscombe transfer theorem covering dependent stopping times without Feller's condition. By combining first-order Lebesgue--Stieltjes integration by parts with the global variance bound of Lemma~\ref{lem:rotar_global_bound}, the scale-invariant $B_m^{-2}$ normalization self-normalizes for arbitrary growing variance sums and yields unconditional bounds in the parameter-free characteristic $\kappa_{\nu_n}^{\mathrm{rand}}$.

Two limitations of the present approach point to natural open problems:
\begin{enumerate}[label=(\arabic*)]
    \item \textbf{Closing the smoothing exponent gap and establishing necessity:} While Theorem~\ref{thm:trotter_rate}(c) is sharp on $C_B^3(\RR)$, elementary smoothing yields $\Delta_{\nu_n} = O((\kappa_{\nu_n}^{\mathrm{rand}})^{1/4})$ and $W_1 = O((\kappa_{\nu_n}^{\mathrm{rand}})^{1/3})$, leaving a gap relative to the atomic lower-bound barriers $\Omega(\kappa^{1/3})$ and $\Omega(\kappa^{2/3})$ of Proposition~\ref{prop:lower_bounds}(b) (and relative to the linear scaling $\Delta_{\nu_n} \approx 0.12\,\kappa_{\nu_n}^{\mathrm{rand}}$ observed for smooth mixtures in Example~\ref{ex:nonfeller}). Determining the sharp worst-case exponents for $\Delta$ and $W_1$ across the Rotar class---and establishing a non-Fourier operator-theoretic proof of necessity under random Feller conditions---remains open.
    \item \textbf{Unifying dependent random indices with random-only Rotar conditions:} Theorem~\ref{thm:trotter_rate} allows deterministic Rotar to fail along sparse index sets when $\nu_n$ is independent of $(X_j)$ (Example~\ref{ex:sparse_random}), whereas Theorem~\ref{thm:anscombe_rotar} allows dependent stopping times $\nu_n$ under deterministic decay $\kappa_m \to 0$. Establishing a unified non-Fourier random Rotar CLT for dependent stopping times requiring only $\kappa_{\nu_n}^{\mathrm{rand}} \to 0$ (without deterministic $\kappa_m \to 0$) is an interesting direction for future work.
\end{enumerate}

\subsection*{Data and code availability}
No external empirical datasets were used in this study. The Lean~4 formalization (\texttt{Papers.\allowbreak Y2026\allowbreak Random\allowbreak Rotar\allowbreak Trotter}, together with \texttt{lean-\allowbreak toolchain}, \texttt{lakefile.\allowbreak toml}, \texttt{lake-\allowbreak manifest.\allowbreak json}, and \texttt{AxiomAudit.lean}) and the R reproduction script (\texttt{r\_scripts/\allowbreak plot\_nonfeller\_rotar.R}) generating Figure~\ref{fig:nonfeller_rotar} are publicly available at \url{https://github.com/tmtpapers/random--rotar-trotter} and permanently archived on Zenodo (\href{https://doi.org/10.5281/zenodo.24963497}{\texttt{doi:10.5281/zenodo.24963497}}).

%% file: sections/05_appendix.tex
\section{Technical Calculations and Example Verifications}
\label{sec:appendix}

\subsection{Polynomial cutoff norms and multi-regime bound constants}
\label{subsec:app_constants}

\begin{proof}[Regularity and norms of $\psi_7$ in Lemma~\ref{lem:smoothing}]
Direct differentiation of $\psi_7(u) = 1 - 35u^4 + 84u^5 - 70u^6 + 20u^7$ on $(0,1)$ gives
\begin{align*}
\psi_7'(u) &= -140\,u^3(1 - u)^3, \\
\psi_7''(u) &= -420\,u^2(1 - u)^2(1 - 2u), \\
\psi_7'''(u) &= -840\,u(1 - u)(5u^2 - 5u + 1).
\end{align*}
At $u = 0$ and $u = 1$, $\psi_7'(u) = \psi_7''(u) = \psi_7'''(u) = 0$, and $\psi_7(0) = 1$, $\psi_7(1) = 0$, so $\psi_7 \in C_B^3(\RR)$ and $\psi_7' \le 0$ everywhere. Maximizing $|\psi_7'(u)|$ on $[0,1]$ occurs at $u = 1/2$, giving $\|\psi_7'\|_\infty = 35/16 = 2.1875$. Setting $\psi_7'''(u) = 0$ yields $u \in \{0, 1, \frac{1}{2} \pm \frac{\sqrt{5}}{10}\}$, at which $|\psi_7''(\frac{1}{2} \pm \frac{\sqrt{5}}{10})| = \frac{168\sqrt{5}}{50} \approx 7.51319 < 7.514$. Differentiating $\psi_7'''$ gives $\psi_7^{(4)}(u) = -840(1 - 2u)(10u^2 - 10u + 1)$, whose roots in $(0,1)$ are $u = 1/2$ and $u = \frac{1}{2} \pm \frac{\sqrt{15}}{10}$; evaluating $|\psi_7'''|$ at these points gives $|\psi_7'''(1/2)| = 105/2 = 52.5$ and $|\psi_7'''(\frac{1}{2} \pm \frac{\sqrt{15}}{10})| = 42$, hence $\|\psi_7'''\|_\infty = 52.5$.
\end{proof}

\begin{proof}[Constant optimization and truncation in Theorem~\ref{thm:kolmogorov_wasserstein_rates}]
\emph{1. Kolmogorov constants in $\kappa := \kappa_{\nu_n}^{\mathrm{rand}} \in [0, 1]$.} From $\Delta_{\nu_n} \le A_1 \kappa / h^3 + h / \sqrt{2\pi}$ ($0 < h \le 1$, where $A_1 := 2\|\psi_7'\|_\infty + \|\psi_7''\|_\infty + \frac{1}{2}\|\psi_7'''\|_\infty < 4.375 + 7.514 + 26.25 = 38.139 \le 38.145$), if $\kappa = 0$ then letting $h \to 0^+$ yields $\Delta_{\nu_n} = 0$. For $0 < \kappa \le \kappa_0 := (3 A_1 \sqrt{2\pi})^{-1} \approx 3.486 \times 10^{-3}$ (in particular for $\kappa \le 3.4 \times 10^{-3}$), the minimizer $h_* := (3 A_1 \sqrt{2\pi}\,\kappa)^{1/4}$ satisfies $h_* \le 1$ and gives
\[
\Delta_{\nu_n} \le \left((3 A_1 \sqrt{2\pi})^{-3/4} A_1 + (3 A_1 \sqrt{2\pi})^{1/4}(2\pi)^{-1/2}\right)\kappa^{1/4} < 2.19\,\kappa^{1/4},
\]
proving~\eqref{eq:kolm_kappa_tight}. For $\kappa > \kappa_0$, the trivial bound $\Delta_{\nu_n} \le 1$ yields $\Delta_{\nu_n} \le \kappa_0^{-1/4}\kappa^{1/4} < 4.12\,\kappa^{1/4}$.

\smallskip\noindent
\emph{2. Truncation of unbounded $g \in \mathrm{Lip}(1)$ and multi-regime $W_1$ constants.} Fix $g \in \mathrm{Lip}(1)$. For each $M \in \NN$, define the bounded $1$-Lipschitz clamping $g_M(x) := \max(-M, \min(M, g(x)))$, so that $(g_M)_h(y) := \EE[g_M(y + hX^*)] \in C_B^3(\RR)$ satisfies the derivative bounds of Lemma~\ref{lem:smoothing}. Since $|g_M(u)| \le |g(u)| \le |g(0)| + |u|$ and $\EE|S_{\nu_n}/B_{\nu_n}| \le (\EE[(S_{\nu_n}/B_{\nu_n})^2])^{1/2} = 1 < \infty$, applying Theorem~\ref{thm:trotter_rate}(b)--(c) to $(g_M)_h$ and letting $M \to \infty$ by dominated convergence yields, for all $h > 0$,
\begin{align*}
W_1\!\left(\frac{S_{\nu_n}}{B_{\nu_n}},\, X^*\right) &\le \frac{2 e^{-1/2}}{\sqrt{2\pi}\,h^2}\,\Lambda_{\nu_n} + 2h\sqrt{\frac{2}{\pi}}, \\
W_1\!\left(\frac{S_{\nu_n}}{B_{\nu_n}},\, X^*\right) &\le \max\!\left(2 + \frac{\sqrt{2/\pi}}{h},\, \frac{2 e^{-1/2}}{\sqrt{2\pi}\,h^2}\right)\kappa + 2h\sqrt{\frac{2}{\pi}}.
\end{align*}
In the first inequality, setting $h = e^{-1/6}\Lambda_{\nu_n}^{1/3}$ gives $3e^{-1/6}\sqrt{2/\pi}\,\Lambda_{\nu_n}^{1/3} \approx 2.026\,\Lambda_{\nu_n}^{1/3} \le 2.03\,\Lambda_{\nu_n}^{1/3}$. In the second inequality, let $h_{\mathrm{crit}} \approx 0.3313$ be the positive root of $2h^2 + \sqrt{2/\pi}\,h = 2e^{-1/2}/\sqrt{2\pi}$. If $0 < \kappa \le 0.059$, then $h := e^{-1/6}\kappa^{1/3} < 0.33 < h_{\mathrm{crit}}$, so the maximum equals $2e^{-1/2}/(\sqrt{2\pi}\,h^2)$ and we obtain $W_1 \le 2.03\,\kappa^{1/3}$. If $0.059 < \kappa \le 0.27$, setting $h = 1/2$ gives $W_1 \le (2 + 2\sqrt{2/\pi})\kappa + \sqrt{2/\pi} \le 2.74\,\kappa^{1/3} \le 2.79\,\kappa^{1/3}$. Finally, if $\kappa > 0.27$, the elementary bound $W_1(S_{\nu_n}/B_{\nu_n}, X^*) \le \EE|S_{\nu_n}/B_{\nu_n}| + \EE|X^*| \le 1 + \sqrt{2/\pi} < 1.7979 \le 2.79\,\kappa^{1/3}$ holds.
\end{proof}

\subsection{Verifications of Examples~\ref{ex:nonfeller}--\ref{ex:stopping_time}}
\label{subsec:app_examples}

\begin{proof}[Verification of Example~\ref{ex:nonfeller}]
(i) Since $Z_j$ and $R_j$ are independent with mean $0$ and variance $1$, $\EE[X_j] = 0$, $\Var(X_j) = \sigma_j^2$, and $B_m^2 = 2^{m-1}$ for all $m \ge 1$ by induction. Since $\delta_j > 0$, $X_j/\sigma_j$ has density $\frac{1}{2}\phi_{\sqrt{1-\delta_j^2}}(v-\delta_j) + \frac{1}{2}\phi_{\sqrt{1-\delta_j^2}}(v+\delta_j)$ and is strictly non-Gaussian.

(ii) For all $m \ge 2$, $\max_{1 \le j \le m} \sigma_j^2 / B_m^2 = 2^{m-2}/2^{m-1} = 1/2$, so for $n \ge 2$ ($\nu_n \ge 2$ everywhere) the random Feller ratio is identically $1/2$.

(iii) Set $\tilde{X}_j := X_j/\sigma_j$ with CDF $\tilde{F}_j$ and $I_j := \int_{\RR} |v|\,|\tilde{F}_j(v) - \Phi(v)|\,dv$. As $j \to \infty$, $\delta_j \to 0$ gives $\tilde{F}_j(v) \to \Phi(v)$ pointwise, while $|\tilde{X}_j| \le |Z_j| + 1$ gives $|v|\,|\tilde{F}_j(v) - \Phi(v)| \le |v|(\PP(|Z_1|+1 \ge |v|) + \PP(|X^*| \ge |v|))$, which is integrable since $\EE[(|Z_1|+1)^2] < \infty$. By DCT, $I_j \to 0$. Substituting $u = \sigma_j v$ gives $\kappa_m \le B_m^{-2}\sum_{j=1}^m \sigma_j^2 I_j \to 0$ by the Toeplitz summation theorem, hence $\kappa_{\nu_n}^{\mathrm{rand}} = \EE[\kappa_{\nu_n}] \to 0$ by bounded convergence.
\end{proof}

\begin{proof}[Verification of Example~\ref{ex:sparse_random}]
(i) At $m = m_k = 2^k$, retaining only the $j = m_k$ summand in $\kappa_{m_k}$ and substituting $u = \sigma_{m_k} v$ ($\sigma_{m_k}/B_{m_k} = 1/\sqrt{2}$) gives $\kappa_{m_k} \ge \frac{1}{2}\int_{\RR} |v|\min(|v|/\sqrt{2}, 1)\,|F_{R_1}(v)-\Phi(v)|\,dv = c_0 \approx 0.1757 > 0$. For $m \in [m_k + 1, m_{k+1} - 1]$, every $X_j$ with $j \notin \mathcal{M}$ is Gaussian ($F_j - \Phi_j \equiv 0$), so Lemma~\ref{lem:rotar_global_bound} gives $\kappa_m \le B_m^{-2}\sum_{r=2}^{k} \sigma_{m_r}^2 \le B_{m_k}^2 / B_{m_k + 1}^2 = 1/(k+1) \to 0$. In particular, $\kappa_{m_k - 1} \le 1/k \to 0$ implies $S_{m_k - 1}/B_{m_k - 1} \xrightarrow{d} X^*$ by Theorem~\ref{thm:trotter_rate}, so $S_{m_k}/B_{m_k} = \frac{1}{\sqrt{2}}R_k + \frac{1}{\sqrt{2}}(S_{m_k - 1}/B_{m_k - 1}) \xrightarrow{d} \frac{1}{\sqrt{2}}(R_1 + X^*) \not\sim \mathcal{N}(0, 1)$ (fourth moment $5/2 \ne 3$).

(ii) By induction $B_{m_k}^2 \ge 2^{k-1}(k-1)!$, so for $m \in [m_k + 1, m_{k+1} - 1]$ we have $B_m^2 - B_{m_k + 1}^2 < 2^k$ and $\max_{1 \le j \le m} \sigma_j^2 / B_m^2 \ge k B_{m_k}^2 / ((k+1)B_{m_k}^2 + 2^k) \to 1$, whence $\EE[B_{\nu_n}^{-2}\max_{1 \le j \le \nu_n}\sigma_j^2] \to 1$.

(iii) For $n \ge 4$, $\{n, \dots, 2n-1\}$ contains at most one power of $2$, so $\PP(\nu_n \in \mathcal{M}) \le 1/n$, while on $\{\nu_n \notin \mathcal{M}\}$ we have $\kappa_{\nu_n} \le 1/(\lfloor \log_2 n \rfloor + 1) \le 1/\log_2 n$. Thus $\kappa_{\nu_n}^{\mathrm{rand}} \le \frac{1}{n} + \frac{1}{\log_2 n} \to 0$.
\end{proof}

\begin{proof}[Verification of Example~\ref{ex:stopping_time}]
For each $n \ge 2$ and $m \ge 1$, $\{\nu_n \le m\}$ equals $\emptyset$ if $m < n$, $\{X_1 \le 0\} \in \mathcal{F}_1 \subset \mathcal{F}_n$ if $m = n$, and $\Omega$ if $m \ge n+1$; hence $\nu_n$ is a finite $\mathcal{F}_m$-stopping time. Since $B_m^2 = 2^{m-1}$ for all $m \ge 1$ and $n \ge 2$, we have $B_{\nu_n}^2 / B_n^2 = 2^{\nu_n - n} = 2^{\ind_{\{X_1 > 0\}}} = 1 + \ind_{\{X_1 > 0\}} = \tau$ identically, where $\tau$ is $\mathcal{F}_1$-measurable with $\PP(\tau = 1) = \PP(\tau = 2) = 1/2$. Moreover, $\frac{S_{n+1}}{B_{n+1}} - \frac{S_n}{B_n} = \frac{1}{\sqrt{2}}\frac{X_{n+1}}{\sigma_{n+1}} - \left(1 - \frac{1}{\sqrt{2}}\right)\frac{S_n}{B_n}$ converges in distribution to $\mathcal{N}(0, 2 - \sqrt{2})$ (by independence of $X_{n+1}$ and $S_n$, since $X_{n+1}/\sigma_{n+1} \xrightarrow{d} \mathcal{N}(0, 1)$ and $S_n/B_n \xrightarrow{d} \mathcal{N}(0, 1)$) and hence does not converge to $0$ in probability, whereas Example~\ref{ex:nonfeller}(iii) gives $\kappa_m \to 0$; thus Theorem~\ref{thm:anscombe_rotar} yields $S_{\nu_n}/B_{\nu_n} \xrightarrow{d} \mathcal{N}(0, 1)$.
\end{proof}